\documentclass[11pt]{amsart}

\usepackage{amsmath,amssymb,amscd,amsthm,mathtools}
\usepackage{enumitem}
\usepackage{xcolor}
\usepackage{mathrsfs}
\usepackage[top=35mm,bottom=35mm,left=30mm,right=30mm]{geometry}
\usepackage{cite}
\usepackage[backref,colorlinks,citecolor=red,anchorcolor=black,linkcolor=blue]{hyperref}

\allowdisplaybreaks[4]
\renewcommand*{\backref}[1]{}

\newcommand{\R}{\mathbb R}

\newcommand{\cC}{\mathcal C}
\newcommand{\cP}{\mathcal P}

\newcommand{\1}{\mathbf 1}

\newcommand{\eps}{\varepsilon}
\DeclareMathOperator{\vol}{vol}

\renewcommand{\pmod}[1]{\mkern5mu(\mathrm{mod}\ #1)}

\newcommand{\pmat}[4]{\begin{pmatrix} #1 & #2 \\ #3 & #4\end{pmatrix}}

\def\Z{\mathbb{Z}}
\def\C{\mathbb{C}}
\def\E{\mathbb{E}}
\def\Q{\mathbb{Q}}
\def\F{\mathbb{F}}
\def\T{\mathbb{T}}

\def\le{\leqslant}
\def\ge{\geqslant}

\DeclareMathOperator{\rank}{rank}
\DeclareMathOperator{\wt}{wt}

\makeatletter
\NewCommandCopy\@@pmod\pmod
\DeclareRobustCommand{\pmod}{\@ifstar\@pmods\@@pmod}
\def\@pmods#1{\mkern4mu({\operator@font mod}\mkern 6mu#1)}
\makeatother

\newtheorem{theorem}{Theorem}[section]

\newtheorem{lemma}[theorem]{Lemma}

\newtheorem{proposition}[theorem]{Proposition}

\numberwithin{equation}{section}

\title[Quadratic forms in seven prime variables]{Quadratic forms in seven prime variables}
\date{15 December 2026}
\hypersetup{pdftitle={Quadratic forms in seven prime variables}}

\author{Zhaochen Pei}
\address[Zhaochen Pei]
{School of Mathematical Sciences, University of Science and Technology of China, Hefei, Anhui, 230026, P.R. China}
\email{bacon525@mail.ustc.edu.cn}

\begin{document}

\begin{abstract}
We count representations of an integer $N$ by a quadratic form
$\mathcal Q$ in seven primes $p_j\le X$, with weight
$\prod_{j=1}^7\log p_j$. For a nonempty Zariski open set of forms,
including forms of rank five, we obtain the expected asymptotic
formula with error $O_{A,C,\mathcal Q}(X^5(\log X)^{-A})$ for every
$A,C>0$, uniformly for $|N|\le CX^2$. We require a nonsingular
off-diagonal block of order three and a coordinate support condition.
On the narrow arcs, differencing in five variables leads to an average
of five correlations. We bound the contribution of the regular
directions in terms of the five $L^{5/2}$ norms and obtain the
logarithmic saving by approximating the prime weights in the Gowers
$U^3$ norm.
\end{abstract}

\maketitle
\setlength{\parskip}{2pt}

\section{Introduction}\label{sec:introduction}

Let $\mathcal Q(v)=v^TMv$, where $M$ is a symmetric $7\times7$ matrix
with integral entries. For a given integer $N$, we are interested in
the number of representations
\begin{equation*}
    \mathcal Q(p_1,\ldots,p_7)=N,\qquad p_1,\ldots,p_7\le X,
\end{equation*}
where the $p_j$ are primes. For an integer $X\ge2$, put
$[X]=\{1,\ldots,X\}$ and $\vartheta(n)=(\log n)\1_{n\ {\rm prime}}$.
We count these representations with logarithmic weights and write
\begin{equation}\label{eq:intro-count}
    R_{\mathcal Q}(N;X)=
    \sum_{\substack{v\in[X]^7\\ \mathcal Q(v)=N}}
    \prod_{j=1}^7\vartheta(v_j).
\end{equation}
By the prime number theorem,
$\sum_{N\in\Z}R_{\mathcal Q}(N;X)=(\sum_{p\le X}\log p)^7\sim X^7$.
Since $|\mathcal Q(v)|\ll_{\mathcal Q}X^2$ for $v\in[X]^7$, the
natural scale for \eqref{eq:intro-count} is $X^5$. In this paper we
obtain an asymptotic formula on this scale, uniformly in $N$, for a
nonempty Zariski open set of forms which includes forms of rank five.

Liu~\cite{Liu} obtained an asymptotic formula for a class of quadratic
forms in ten or more prime variables. Zhao~\cite[Theorem~1.1 and Remark~3.5]{Zhao2016} proved
such a formula for all integral quadratic forms of rank at least nine.
For generic forms in eight variables, Green~\cite{Green} grouped
the variables into two sets of four and used the Weil representation
to estimate the exponential sums on the minor arcs.

The off-diagonal rank of a quadratic form is the maximum rank of a
submatrix of its coefficient matrix with disjoint row and column
index sets. For off-diagonal rank one or two,
Dobrowolski~\cite{dobrowolski} obtained an asymptotic formula provided
the rank of the form is at least six or eight, respectively.
Kowalska~\cite[Theorem~1.1]{Kowalska} treated nonsingular forms in
eight prime variables of off-diagonal rank three.

For translation invariant indefinite forms, a related problem is to
find a zero in distinct primes belonging to a set of relative density
$\gg_{\mathcal Q}(\log\log X)^{-c}$ for some absolute $c>0$.
Zhao~\cite{Zhao2022} treated forms of off-diagonal rank at least five
in ten or more variables. Pei, Tan, Zhang and Zhao~\cite{ptzz} developed
Green's method to treat pan-generic forms in eight variables.

\subsection{The coefficient conditions and the main theorem}

We consider the case of off-diagonal rank three, the largest possible
in seven variables. Our additional hypothesis allows $M$ to be singular. The row and column indices of a nonsingular
off-diagonal block of order three determine two disjoint triples of
variables. Denote the remaining variable by $s$. After a permutation
of the variables we may write
\begin{equation}\label{geom:blocks}
    M=\begin{pmatrix} A&B&l\\ B^T&C&m\\ l^T&m^T&c\end{pmatrix},
    \qquad K=\pmat{A}{B}{B^T}{C},\qquad \zeta=\binom{l}{m},
\end{equation}
where $A,B,C$ are $3\times3$ matrices, $A$ and $C$ are symmetric,
$l,m\in\Z^3$ and $c\in\Z$. Thus, for $x\in\Q^6$ and $s\in\Q$,
\begin{equation*}
    \mathcal Q(x,s)=x^TKx+2s\zeta^Tx+cs^2.
\end{equation*}
For $i\in[6]$, put
\begin{equation}\label{geom:section}
    V_i=\{h\in\Q^6:h_i=(Kh)_i=\zeta^Th=0\}.
\end{equation}
Write $\wt(h)$ for the number of nonzero coordinates of $h$.

We say that $\mathcal Q$ is \emph{kernel-generic} if, for some
ordering of the variables in \eqref{geom:blocks}, we have
\begin{equation}\label{geom:invertibility}
    \det B\ne0
\end{equation}
and there is an index $i\in[6]$ for which
\begin{equation*}\tag{S}\label{geom:support}
    \wt(h)+\wt(Kh)\ge8\qquad\text{for every }0\ne h\in V_i.
\end{equation*}
Since $h_i=(Kh)_i=0$ on $V_i$, condition \eqref{geom:support} says
that at most two of the ten entries
\begin{equation*}
    h_a,\quad (Kh)_a,\qquad a\in J_i=[6]\setminus\{i\},
\end{equation*}
can vanish at a nonzero $h\in V_i$. We cannot replace $8$ by $9$
in \eqref{geom:support}. Indeed, since $\dim V_i\ge3$, any two of
these forms vanish simultaneously at some nonzero $h\in V_i$.
By Lemma~\ref{geom:dimension},
\eqref{geom:support} is equivalent to requiring that $\dim V_i=3$
and that any three of these forms be linearly independent on $V_i$.

\begin{theorem}\label{thm:main}
    Let $\mathcal Q$ be a kernel-generic quadratic form in seven variables.
    For any $A_0,C_0>0$, uniformly for integers $N$ with $|N|\le C_0X^2$,
    we have
    \begin{equation}\label{eq:main-asymptotic}
        R_{\mathcal Q}(N;X)
        =\mathfrak S_{\mathcal Q}(N)\sigma_\infty\bigg(\frac{N}{X^2}\bigg)X^5
        +O_{A_0,C_0,\mathcal Q}\big(X^5\log^{-A_0}(2X)\big).
    \end{equation}
    Here the singular series is given by
    \begin{equation}
        \mathfrak S_{\mathcal Q}(N)=\prod_p\sigma_p(N),
        \qquad \sigma_p(N)=\lim_{k\to\infty}\sigma_{p,k}(N),
    \end{equation}
    where
    \begin{equation}
        \sigma_{p,k}(N)=\frac{p^k}{\phi(p^k)^7}
        \#\{z\in((\Z/p^k\Z)^\times)^7:
              \mathcal Q(z)\equiv N\pmod{p^k}\}.
    \end{equation}
    The real density is given by
    \begin{equation}
        \sigma_\infty(t)=\lim_{\eta\downarrow0}\frac1{2\eta}
        \vol\{y\in[0,1]^7:|\mathcal Q(y)-t|<\eta\}.
    \end{equation}
\end{theorem}

By Section~\ref{sec:major}, the singular series converges absolutely
and $\sigma_\infty$ is continuous. Formula \eqref{eq:main-asymptotic}
allows vanishing local factors. For fixed $N$ with
$\mathfrak S_{\mathcal Q}(N)\sigma_\infty(0)>0$, we have
\begin{equation*}
    R_{\mathcal Q}(N;X)\sim
    \mathfrak S_{\mathcal Q}(N)\sigma_\infty(0)X^5.
\end{equation*}

We give a criterion for \eqref{geom:support} in terms of the minors
of $M$. Fix $i$ and put $J=J_i$. Let $U,T\subseteq J$ with
$|U|+|T|=3$. Setting $h_i=0$ and $h_a=0$ for $a\in U$, we are left
with the equations $(Kh)_b=0$ for $b\in\{i\}\cup T$ and $\zeta^Th=0$
in the $5-|U|$ remaining coordinates. Since $5-|U|=2+|T|$,
\eqref{geom:support} holds for this $i$ if and only if
\begin{equation*}
    \det M_{\{i,7\}\cup T,\,J\setminus U}\ne0
    \qquad (U,T\subseteq J,\quad |U|+|T|=3).
\end{equation*}
Here $U$ and $T$ need not be disjoint. Taking $U=\varnothing$
gives $\rank M\ge5$.

For a fixed ordering of the variables and a fixed $i$, the two
conditions therefore define a Zariski open set in the space of
symmetric $7\times7$ matrices. This set contains integral matrices
of rank exactly five. Indeed, let $H$ be a $7\times5$ matrix of
indeterminates and put $D=\operatorname{diag}(d_1,\ldots,d_5)$.
For $R,S\subseteq[7]$ with $|R|=|S|=r\le5$, the coefficient
of $d_1\cdots d_r$ in
$\det((HDH^T)_{R,S})$ is
$\det H_{R,[r]}\det H_{S,[r]}$ by the Cauchy--Binet formula.
This is a nonzero polynomial. Hence the product of all the above
minors and $\det B$ is a nonzero polynomial even on substituting
$M=HDH^T$. We may therefore choose integral entries of $H$ and $D$
for which the product is nonzero, and then $\rank M=5$.

\subsection{Outline of the proof}

We use the Hardy--Littlewood circle method and write
$\alpha=r/q+\beta/X^2$. The major arcs give the main term in
\eqref{eq:main-asymptotic}. On the outer minor arcs the $3+3+1$
decomposition and the large sieve give a factor $|\beta|^{-3/2}$.
On the narrow arcs we first consider good squarefree $q$.
Cauchy's inequality followed by orthogonality in the $i$th and
seventh variables restricts the shifts to those satisfying
\eqref{geom:section} modulo $q$. We use \eqref{geom:support} to
estimate the resulting average of five correlations, applying
Fourier inversion to the Heath--Brown model and the $U^3$ estimate
in~\cite{ff} to the remainder. We pass to general moduli in
Section~\ref{sec:all-moduli-expanded}.

\subsection{Notation}

Write $[k]=\{1,\ldots,k\}$, $\T=\R/\Z$, $e(t)=e^{2\pi it}$
and $e_q(t)=e(t/q)$. We denote the indicator of $E$ by $\1_E$.
Let $\phi(q)$, $\tau(q)$ and $\omega(q)$ denote Euler's totient,
the number of divisors and the number of distinct prime factors of
$q$, respectively. For $q=1$ we use the one-element ring.
We write $M_{I,J}$ for the submatrix with rows in $I$ and columns
in $J$, and $B^{-T}=(B^T)^{-1}$. Unless otherwise specified,
ranks and linear independence are over $\Q$. Implied constants may
depend on $\mathcal Q$.

On a finite abelian group $G$ we use normalized counting measure.
Thus for $f,g:G\to\C$ we write
\begin{equation*}
    \E_{x\in G}f(x)=\frac1{|G|}\sum_{x\in G}f(x),\qquad
    \langle f,g\rangle=\E_{x\in G}\overline{f(x)}g(x),\qquad
    \|f\|_p=\big(\E_{x\in G}|f(x)|^p\big)^{1/p}
    \quad(1\le p<\infty).
\end{equation*}
For $G=\Z/q\Z$ we write $\widehat f(r)=\E_{x\in G}f(x)e_q(-rx)$.
With this normalization,
\begin{equation*}
    f(x)=\sum_{r\in G}\widehat f(r)e_q(rx),\qquad
    \|\widehat f\|_{\ell^1}=\sum_{r\in G}|\widehat f(r)|.
\end{equation*}

For $f:G\to\C$ the Gowers $U^3$ norm is defined by
\begin{equation}\label{eq:gowers-definition}
    \|f\|_{U^3(G)}^8=
    \E_{x,h_1,h_2,h_3\in G}
    \prod_{\epsilon\in\{0,1\}^3}
    \cC^{|\epsilon|}f(x+\epsilon\cdot h),
\end{equation}
where $\cC$ denotes conjugation, $|\epsilon|=\epsilon_1+\epsilon_2+\epsilon_3$
and $h=(h_1,h_2,h_3)$. The $U^3$ norm is invariant under translation
and multiplication by a character. By the triangle inequality,
averaging translates does not increase this norm.

\section{Geometric preliminaries}\label{sec:geometry}

Fix the ordering of the variables in \eqref{geom:blocks}. For $i\in[6]$
recall the definition of $V_i$ in \eqref{geom:section} and put
$J_i=[6]\setminus\{i\}$. On $V_i$ define the ten linear forms
\begin{equation*}
    L_a(x)=x_a,\qquad N_a(x)=(Kx)_a,\qquad a\in J_i.
\end{equation*}

\begin{lemma}\label{geom:dimension}
    For a fixed $i$, condition \eqref{geom:support} holds if and only if
    $\dim V_i=3$ and any three of the ten forms $L_a,N_a$, $a\in J_i$,
    are linearly independent on $V_i$. In particular,
    \eqref{geom:support} implies that $\zeta\ne0$.
\end{lemma}
\begin{proof}
    Since $x_i=(Kx)_i=0$ on $V_i$, the sum $\wt(x)+\wt(Kx)$ counts
    precisely the forms which do not vanish at $x$. Thus
    \eqref{geom:support} is equivalent to the injectivity of the map
    from $V_i$ to $\Q^3$ given by any three of the ten forms.
    As $V_i$ is defined by three equations in six variables,
    $\dim V_i\ge3$. Hence each such map must be an isomorphism,
    which gives the equivalence. If $\zeta=0$, then $\dim V_i\ge4$,
    a contradiction.
\end{proof}

\subsection{Nondegeneracy in the two triples}

For the estimate in Section~\ref{sec:outer} we shall need a
coordinate in each triple for which the coefficients of both the
translation and the modulation are nonzero. The following lemma
applies whichever triple contains $i$.

\begin{lemma}\label{geom:nonseparation}
    Suppose that $\det B\ne0$ and that \eqref{geom:support} holds for
    some $i\in[6]$. Put
    \begin{equation}\label{geom:hkad}
        h=B^{-T}m,\qquad a=l-Ah,\qquad
        k=B^{-1}l,\qquad d=m-Ck.
    \end{equation}
    Then there exist $u,v\in[3]$ such that
    \begin{equation}\label{geom:NS}
        h_ua_u\ne0,\qquad k_vd_v\ne0.
    \end{equation}
\end{lemma}
\begin{proof}
    Let $e_1,\ldots,e_6$ be the coordinate vectors in $\Q^6$.
    Since $Ah+a=l$, $B^Th=m$, $Bk=l$ and $Ck+d=m$, we have
    \begin{equation}\label{geom:zeta-relations}
        \zeta=\sum_{j=1}^3(h_jKe_j+a_je_j)
             =\sum_{j=1}^3(k_jKe_{3+j}+d_je_{3+j}).
    \end{equation}
    Take $T=\{1,2,3\}$ or $\{4,5,6\}$ and write the corresponding
    expression in \eqref{geom:zeta-relations} as
    $\zeta=\sum_{j\in T}(u_jKe_j+v_je_j)$. For $x\in V_i$,
    the symmetry of $K$ gives
    \begin{equation*}
        0=\zeta^Tx=\sum_{j\in T\setminus\{i\}}
             \bigl(u_jN_j(x)+v_jL_j(x)\bigr).
    \end{equation*}
    Suppose that $u_jv_j=0$ for every $j\in T$. Then at most three
    forms occur with nonzero coefficients. By Lemma~\ref{geom:dimension},
    $u_j=v_j=0$ for all $j\in T\setminus\{i\}$. It follows that
    $\zeta\in\operatorname{span}\{e_i,Ke_i\}$. Thus the equation
    $\zeta^Tx=0$ follows from $x_i=(Kx)_i=0$, giving $\dim V_i\ge4$.
    This contradicts Lemma~\ref{geom:dimension}. Applying the argument
    to each of the two triples proves \eqref{geom:NS}.
\end{proof}

\begin{lemma}\label{geom:core-rank}
    Suppose that \eqref{geom:support} holds for $i$. For every
    three-element set $T\subset J_i$ we have
    \begin{equation}\label{geom:rank-five-minor}
        \det M_{\{i,7\}\cup T,\,J_i}\ne0.
    \end{equation}
    In particular, $\rank M\ge5$.
\end{lemma}
\begin{proof}
    Let $y\in\Q^{J_i}$ lie in the kernel of this matrix and put
    $x_i=0$, $x_{J_i}=y$. The rows indexed by $i$ and $7$ give
    $(Kx)_i=\zeta^Tx=0$, so $x\in V_i$. The remaining three rows give
    $N_a(x)=0$ for $a\in T$. By Lemma~\ref{geom:dimension}, $x=0$,
    and hence $y=0$.
\end{proof}

\subsection{Reduction at good primes}

Fix $i$ satisfying \eqref{geom:support} and put
\begin{equation}\label{geom:B2}
    I=\{i,7\},\qquad J=[7]\setminus I=J_i,\qquad
    B_2=M_{I,J},\qquad C_5=M_{J,J}.
\end{equation}
Write $V=\ker(B_2:\Q^J\to\Q^2)$. For $y\in\Q^J$ let $\iota_i y$
be the vector $x\in\Q^6$ with $x_i=0$ and $x_J=y$. Then
\begin{equation*}
    B_2y=\binom{(Kx)_i}{\zeta^Tx},\qquad (Kx)_J=C_5y.
\end{equation*}
Thus $\iota_i$ maps $V$ isomorphically onto $V_i$. In particular,
$\rank B_2=2$ by Lemma~\ref{geom:dimension}.

Choose $S\subset J$ with $|S|=2$ such that $D=M_{I,S}$ is invertible,
and put $F=J\setminus S$. We order each index set increasingly.
Writing $t=y_F\in\Q^3$, we see that $B_2y=0$ if and only if
\begin{equation}\label{geom:kernel-chart}
    y_S=-D^{-1}M_{I,F}t,\qquad y_F=t.
\end{equation}
Let $G$ be the $5\times3$ matrix whose rows are indexed by $J$ and
satisfy
\begin{equation}\label{geom:G}
    G_{S,*}=-D^{-1}M_{I,F},\qquad G_{F,*}=I_3.
\end{equation}
Then $t\mapsto Gt$ is an isomorphism from $\Q^3$ onto $V$ with
inverse $y\mapsto y_F$.

For $q\ge1$ put
\begin{equation}\label{geom:V-kernel}
    V(q)=\ker\bigl(B_2:(\Z/q\Z)^J\longrightarrow(\Z/q\Z)^2\bigr).
\end{equation}
On $V$ and on $V(q)$ we write
\begin{equation}\label{geom:local-forms}
    L_a(y)=y_a,\qquad N_a(y)=(C_5y)_a,\qquad a\in J.
\end{equation}
Under the identification $x=\iota_i y$ these are the original
coordinate forms and their reductions modulo $q$. We use the same
symbols for the forms obtained by substituting $y=Gt$ in
\eqref{geom:local-forms}, namely
\begin{equation}\label{geom:q3}
    L_a(t)=(Gt)_a,\qquad N_a(t)=(C_5Gt)_a,\qquad a\in J.
\end{equation}

Let $E$ run over the $3\times3$ matrices formed by choosing three
distinct rows from the ten rows of $G$ and $C_5G$. By Lemma~\ref{geom:dimension}
and \eqref{geom:q3}, each $\det E$ is a nonzero rational number.
Fix $u,v$ as in \eqref{geom:NS}. Let $\cP_M$ consist of the primes
dividing $2\det B\det D$ and those dividing the numerator or
denominator, in lowest terms, of any of the numbers
$\det E$, $h_ua_u$ and $k_vd_v$. With the above choices fixed,
$\cP_M$ is a finite set depending only on $M$. We call a positive
integer $q$ \emph{good} if all its prime factors lie outside $\cP_M$.

\begin{lemma}\label{geom:good-independence}
    For every good $q$ the map
    \begin{equation}\label{geom:chart-ring}
        (\Z/q\Z)^3\longrightarrow V(q),\qquad t\longmapsto Gt,
    \end{equation}
    is a $\Z/q\Z$-linear isomorphism. In particular, $|V(q)|=q^3$.
    The coefficient matrix of any three of the ten forms in
    \eqref{geom:q3} is invertible over $\Z/q\Z$.
\end{lemma}
\begin{proof}
    Since $(q,\det D)=1$, the entries of $D^{-1}$ and hence of $G$
    are well defined modulo $q$. Solving $B_2y=0$ as in
    \eqref{geom:kernel-chart} shows that $y\mapsto y_F$ is the inverse
    of \eqref{geom:chart-ring}. For each $E$ above, both the numerator
    and denominator of $\det E$ are coprime to $q$. Thus $\det E$ is
    a unit modulo $q$, as required.
\end{proof}

\section{The circle method}\label{sec:dissection}

Let $\mathcal Q$ be kernel-generic. We keep the ordering of the
variables and the index $i$ fixed so that \eqref{geom:invertibility}
and \eqref{geom:support} hold.
Put
\begin{equation*}
    S(\alpha)=\sum_{v\in[X]^7}e(\alpha\mathcal Q(v))
                           \prod_{j=1}^7\vartheta(v_j).
\end{equation*}
By orthogonality,
\begin{equation*}
    R_{\mathcal Q}(N;X)=\int_\T S(\alpha)e(-N\alpha)\,d\alpha.
\end{equation*}

Fix $A_0>0$ and choose $d>3A_0+12$ in terms of $A_0$. Put
$U=(\log X)^d$ and $Q=(\log X)^b$, where $b>4A_0+4$ is chosen
sufficiently large in terms of $A_0$ and $d$. The further lower bound on $b$ comes from
Proposition~\ref{prop:narrow-shell} and will be specified in
Section~\ref{sec:completion}. We write $\|\cdot\|_\T$ for the distance
to the nearest integer. Define the major arcs by
\begin{equation*}
    \mathfrak M=\bigcup_{\substack{q\le Q\\r\in(\Z/q\Z)^\times}}
       \bigg\{\alpha\in\T:
             \Big\|\alpha-\frac rq\Big\|_\T\le \frac{U}{X^2}\bigg\}.
\end{equation*}
For $q\le X$ and $r\in(\Z/q\Z)^\times$, put
\begin{align*}
    I_{q,r}&=\bigg\{\alpha\in\T:
       \frac U{X^2}<\Big\|\alpha-\frac rq\Big\|_\T\le\frac1{qX}\bigg\},\\
    \widetilde I_{q,r}&=\bigg\{\alpha\in\T:
       \Big\|\alpha-\frac rq\Big\|_\T\le
                  \min\bigg\{\frac U{X^2},\frac1{qX}\bigg\}\bigg\}.
\end{align*}
The outer minor arcs and the narrow arcs are given respectively by
\begin{equation*}
    \mathfrak m_1=\bigcup_{\substack{q\le X\\ r\in(\Z/q\Z)^\times}}I_{q,r},
    \qquad
    \mathfrak m_2=\bigcup_{\substack{Q<q\le X\\ r\in(\Z/q\Z)^\times}}
                                     \widetilde I_{q,r}.
\end{equation*}

\begin{lemma}\label{circ:cover}
    We have $\mathfrak M\cup\mathfrak m_1\cup\mathfrak m_2=\T$.
\end{lemma}
\begin{proof}
    By Dirichlet's approximation theorem, for every $\alpha\in\T$ we
    may write
    \begin{equation*}
        \alpha=\frac rq+\frac{\beta}{X^2}\pmod 1,\qquad
        (r,q)=1,\quad 1\le q\le X,\quad |\beta|\le X/q.
    \end{equation*}
    If $|\beta|>U$, then $\alpha\in I_{q,r}$. Otherwise $\alpha$ lies
    in $\mathfrak M$ or $\mathfrak m_2$ according as $q\le Q$ or $q>Q$.
\end{proof}

We shall use the covering in Lemma~\ref{circ:cover} only to bound the
integral over $\T\setminus\mathfrak M$. In particular, overlaps between
the two families of minor arcs cause no difficulty.

\begin{proposition}[Major arcs]\label{circ:M}
    Uniformly for $N\in\Z$, we have
    \begin{equation}\label{eq:maj-result}
        \int_{\mathfrak M} S(\alpha)e(-N\alpha)\,d\alpha
        =\mathfrak S_{\mathcal Q}(N)\sigma_\infty(N/X^2)X^5
          +O_{A_0,\mathcal Q}\big(X^5(\log X)^{-A_0}\big).
    \end{equation}
\end{proposition}

\begin{proposition}[Outer minor arcs]\label{circ:m1}
    We have
    \begin{equation}\label{eq:circ-m1}
        \int_{\mathfrak m_1}|S(\alpha)|\,d\alpha
         \ll_{A_0,\mathcal Q} X^5(\log X)^{-A_0}.
    \end{equation}
\end{proposition}

\begin{proposition}[Narrow arcs]\label{circ:m2}
    For $b$ sufficiently large in terms of $A_0$ and $d$, we have
    \begin{equation}\label{eq:circ-m2}
        \int_{\mathfrak m_2}|S(\alpha)|\,d\alpha
         \ll_{A_0,\mathcal Q} X^5(\log X)^{-A_0}.
    \end{equation}
\end{proposition}

We prove Propositions~\ref{circ:M} and~\ref{circ:m1} in
Sections~\ref{sec:major} and~\ref{sec:outer}, respectively.
For \eqref{eq:circ-m1} it suffices to use a second moment bound
for $\vartheta$. In the proof of \eqref{eq:circ-m2} we shall also
use an approximation to $\vartheta$ in the $U^3$ norm.

\section{The major arcs}\label{sec:major}

We follow Zhao~\cite[Section~3]{Zhao2016} and
Green~\cite[Section~4]{Green} in the treatment of the major arcs.
For $q\ge1$ and $r\in(\Z/q\Z)^\times$, put
\begin{gather}
    C(q,r)=\sum_{z\in((\Z/q\Z)^\times)^7}e_q(r\mathcal Q(z)),\\
    B_{\mathcal Q,N}(q)=\frac1{\phi(q)^7}
       \sum_{r\in(\Z/q\Z)^\times}C(q,r)e_q(-rN),
       \label{eq:maj-Aq}\\
    \mathcal B_{\mathcal Q,N}=\sum_{q=1}^\infty B_{\mathcal Q,N}(q).
       \label{eq:maj-series}
\end{gather}
In particular, $B_{\mathcal Q,N}(1)=1$. We also put
\begin{gather}
    I(t)=\int_{[0,X]^7}e(t\mathcal Q(u))\,du,
       \label{eq:maj-real-I}\\
    J_{\mathcal Q,N}(X)=\int_\R I(t)e(-Nt)\,dt.
       \label{eq:maj-singular-integral}
\end{gather}

\subsection{Complete sums and the singular series}

\begin{lemma}\label{lem:maj-complete}
    Let $R=\rank_\Q M$. For $q\ge1$, $r\in(\Z/q\Z)^\times$ and
    $h\in(\Z/q\Z)^7$, we have
    \begin{equation}\label{eq:maj-complete}
        \left|\E_{z\in(\Z/q\Z)^7}e_q(r\mathcal Q(z)+h\cdot z)\right|
        \ll_{\mathcal Q}q^{-R/2}.
    \end{equation}
    Consequently, for any $\eps>0$,
    \begin{equation}\label{eq:maj-Aq-bound}
        |B_{\mathcal Q,N}(q)|\ll_{\mathcal Q,\eps}q^{1-R/2+\eps}
    \end{equation}
    uniformly in $N$, and the series \eqref{eq:maj-series}
    converges absolutely and uniformly in $N$.
\end{lemma}

\begin{proof}
    Denote the average in \eqref{eq:maj-complete} by $S_h$.
    Squaring its absolute value and writing the two variables as
    $z+u$ and $z$, we have
    \begin{equation*}
        |S_h|^2=\E_{u\in(\Z/q\Z)^7}e_q(r\mathcal Q(u)+h\cdot u)
                      \E_{z\in(\Z/q\Z)^7}e_q(2rz^TMu).
    \end{equation*}
    The inner average vanishes unless $2Mu\equiv0\pmod q$, since $r$
    is a unit. Hence
    \begin{equation*}
        |S_h|^2\le q^{-7}|\{u\in(\Z/q\Z)^7:2Mu\equiv0\pmod q\}|.
    \end{equation*}
    For $u\in\{0,\ldots,q-1\}^7$, the congruence $2Mu\equiv0\pmod q$
    gives $2Mu=qk$ with $k\ll_{\mathcal Q}1$. Since $\rank_\Q M=R$,
    each such $k$ admits at most $q^{7-R}$ choices for $u$, whence
    $|S_h|^2\ll_{\mathcal Q}q^{-R}$. This proves \eqref{eq:maj-complete}.

    Put $g_q(x)=q\1_{(x,q)=1}/\phi(q)$. For $j\ge1$, subtracting
    the sum over multiples of $p$ from the complete sum modulo $p^j$
    gives
    \begin{equation*}
        \widehat g_{p^j}(h)=
        \frac{p^j\1_{p^j\mid h}-p^{j-1}\1_{p^{j-1}\mid h}}{\phi(p^j)}.
    \end{equation*}
    The coefficient at zero is $1$, and the other $p-1$ nonzero
    coefficients are all $-1/(p-1)$. Thus by the Chinese remainder
    theorem,
    \begin{equation}\label{epsilon}
        \sum_{h\in\Z/q\Z}|\widehat g_q(h)|=2^{\omega(q)}
        \ll_\eps q^\eps.
    \end{equation}
    For fixed $r\in(\Z/q\Z)^\times$, we have
    \begin{equation*}
        \frac{C(q,r)}{\phi(q)^7}
        =\E_{z\in(\Z/q\Z)^7}e_q(r\mathcal Q(z))\prod_{j=1}^7g_q(z_j)
        =\sum_{h\in(\Z/q\Z)^7} S_h\prod_{j=1}^7\widehat g_q(h_j).
    \end{equation*}
    Applying \eqref{eq:maj-complete} and \eqref{epsilon}, and then
    summing over $r$ in \eqref{eq:maj-Aq}, we obtain
    \begin{equation*}
        |B_{\mathcal Q,N}(q)|\ll_{\mathcal Q}
        \phi(q)q^{-R/2}2^{7\omega(q)}
        \ll_{\mathcal Q,\eps}q^{1-R/2+\eps}.
    \end{equation*}
    Since $R\ge5$ by Lemma~\ref{geom:core-rank}, the assertion
    on convergence follows on taking $\eps<1/2$.
\end{proof}

\subsection{The singular integral}

\begin{lemma}\label{lem:maj-real}
    For $t\in\R$ we have
    \begin{equation}\label{eq:maj-I-decay}
        |I(t)|\ll_M X^7(1+X^2|t|)^{-3/2}
                           \big(\log(2+X^2|t|)\big)^{3/2}.
    \end{equation}
    In particular, the integral \eqref{eq:maj-singular-integral}
    converges absolutely, and for $U\ge1$,
    \begin{equation}\label{eq:maj-I-tail}
        \int_{|t|>U/X^2}|I(t)|\,dt
          \ll_M X^5U^{-1/2}\big(\log(2U)\big)^{3/2}.
    \end{equation}
    Moreover, with $\sigma_\infty$ as in Theorem~\ref{thm:main},
    \begin{equation}\label{eq:maj-J-density}
        J_{\mathcal Q,N}(X)=X^5\sigma_\infty(N/X^2).
    \end{equation}
\end{lemma}

\begin{proof}
    In the notation of \eqref{geom:blocks}, write
    \begin{equation}\label{q}
        \mathcal Q(x,y,s)=x^TAx+2x^TBy+y^TCy+2s(l^Tx+m^Ty)+cs^2,
    \end{equation}
    where $x,y\in\R^3$ and $s\in\R$. For fixed $s\in[0,1]$, put
    \begin{equation*}
        I_s(\beta)=\int_{[0,1]^6}e(\beta\mathcal Q(x,y,s))\,dx\,dy,
        \qquad F(\beta)=\int_0^1 I_s(\beta)\,ds.
    \end{equation*}
    By homogeneity,
    \begin{equation}\label{i}
        I(t)=X^7F(X^2t).
    \end{equation}
    Applying Cauchy's inequality in $x$ and expanding the square,
    we obtain
    \begin{align*}
        |I_s(\beta)|^2
        &\le \int_{[0,1]^3}\left|\int_{[0,1]^3}
                  e(\beta\mathcal Q(x,y,s))\,dy\right|^2dx\\
        &\le \int_{[0,1]^6}\prod_{j=1}^3
             \left|\int_0^1 e\big(2\beta x_j(B(y-y'))_j\big)\,dx_j\right|
                 dy\,dy'.
    \end{align*}
    Indeed, the terms depending on $x$ in
    $\mathcal Q(x,y,s)-\mathcal Q(x,y',s)$ sum to $2x^TB(y-y')$.
    For fixed $y'$ make the change of variables $w=B(y-y')$.
    Since $\det B\ne0$, we have $dy=|\det B|^{-1}dw$, and the range
    of $w$ lies in a fixed cube $[-C_M,C_M]^3$. Hence for $|\beta|\ge1$,
    \begin{equation*}
        |I_s(\beta)|^2\ll_M
        \bigg(\int_{-C_M}^{C_M}\min\{1,|\beta w|^{-1}\}\,dw\bigg)^3
        \ll_M |\beta|^{-3}\big(\log(2+|\beta|)\big)^3 .
    \end{equation*}
    For $|\beta|<1$ we use $|I_s(\beta)|\le1$.
    Integrating in $s$ gives \eqref{eq:maj-I-decay} by \eqref{i}.
    On putting $\beta=X^2t$ we get
    \begin{align*}
        \int_{|t|>U/X^2}|I(t)|\,dt
        &=X^5\int_{|\beta|>U}|F(\beta)|\,d\beta\\
        &\ll_M X^5\int_U^\infty\beta^{-3/2}
             \big(\log(2+\beta)\big)^{3/2}\,d\beta
         \ll_M X^5U^{-1/2}\big(\log(2U)\big)^{3/2}.
    \end{align*}

    Let $\nu$ be the image of Lebesgue measure on $[0,1]^7$ under
    $\mathcal Q$. Then $F(\beta)=\int_\R e(\beta v)\,d\nu(v)$.
    Since $F\in L^1(\R)$, Fourier inversion gives a continuous density
    for $\nu$. Averaging it over $(v-\eta,v+\eta)$ and letting
    $\eta\downarrow0$, we have
    \begin{equation*}
        \sigma_\infty(v)=\lim_{\eta\downarrow0}
        \frac{\nu((v-\eta,v+\eta))}{2\eta}
        =\int_\R F(\beta)e(-\beta v)\,d\beta.
    \end{equation*}
    Thus by \eqref{i},
    \begin{equation*}
        J_{\mathcal Q,N}(X)=X^5\int_\R F(\beta)e(-\beta N/X^2)\,d\beta
             =X^5\sigma_\infty(N/X^2).
        \qedhere
    \end{equation*}
\end{proof}

\subsection{The local densities}

The argument of Zhao~\cite[Lemma~3.1]{Zhao2016} gives the
multiplicativity of $B_{\mathcal Q,N}(q)$ in $q$. To identify the
local factors we follow Green~\cite[Section~4]{Green}. By orthogonality,
\begin{equation*}
    \sigma_{p,k}(N)=\frac{1}{\phi(p^k)^7}
    \sum_{a\bmod p^k}\ \sum_{z\in((\Z/p^k\Z)^\times)^7}
       e_{p^k}\big(a(\mathcal Q(z)-N)\big).
\end{equation*}
The term $a=0$ contributes $1$. For $a\ne0$ write $a=p^{k-j}r$,
where $1\le j\le k$ and $r\in(\Z/p^j\Z)^\times$. Each vector in
$((\Z/p^j\Z)^\times)^7$ has $p^{7(k-j)}$ lifts to
$((\Z/p^k\Z)^\times)^7$. Since $\phi(p^k)=p^{k-j}\phi(p^j)$, summing over $r$
for fixed $j$ gives $B_{\mathcal Q,N}(p^j)$. Hence
\begin{equation*}
    \sigma_{p,k}(N)=\sum_{j=0}^k B_{\mathcal Q,N}(p^j).
\end{equation*}
By the absolute convergence in Lemma~\ref{lem:maj-complete}, we obtain
\begin{equation}\label{eq:maj-Euler}
    \sigma_p(N)=\sum_{j=0}^\infty B_{\mathcal Q,N}(p^j),\qquad
    \mathcal B_{\mathcal Q,N}
    =\sum_{q=1}^\infty B_{\mathcal Q,N}(q)
    =\prod_p\sigma_p(N)=\mathfrak S_{\mathcal Q}(N).
\end{equation}

\subsection{Evaluation of the major arcs}

\begin{proof}[Proof of Proposition~\ref{circ:M}]
    Let $q\le Q$, $(r,q)=1$ and $t=\beta/X^2$ with $|\beta|\le U$.
    Splitting the sum into residue classes modulo $q$, we have
    \begin{equation}\label{major:s}
        S(r/q+t)=\sum_{z\in((\Z/q\Z)^\times)^7} e_q(r\mathcal Q(z))
         \sum_{\substack{v\in[X]^7\\ v\equiv z\pmod q}}
             e(t\mathcal Q(v))\prod_{j=1}^7\vartheta(v_j)
         +O\big(X^6\log(2q)\big).
    \end{equation}
    Indeed, if some prime coordinate divides $q$, its total weight is
    at most $\sum_{p\mid q}\log p\le\log q$, and the six remaining
    coordinates have total weight $O(X^6)$ by Chebyshev's estimate.

    For $(a,q)=1$ and any fixed $E_{\mathrm{SW}}>0$, we have
    \begin{equation}\label{eq:maj-SW}
        \sum_{\substack{p\le y\\p\equiv a\pmod q}}\log p
         =\frac{y}{\phi(q)}
         +O_{b,E_{\mathrm{SW}}}\big(X\log^{-E_{\mathrm{SW}}}X\big)
         \qquad(0\le y\le X).
    \end{equation}
    For $y\le\sqrt X$ this follows from the trivial bound. For
    $y>\sqrt X$ we have $q\le(\log y)^{b+1}$ for $X$ sufficiently
    large, so \eqref{eq:maj-SW} follows from the Siegel--Walfisz
    theorem~\cite[Corollary~11.19]{mv}, on removing the prime powers
    of exponent at least two at a cost of $O(\sqrt X\log^2 X)$.

    Fix $z$ in \eqref{major:s}. For $j=1,\ldots,7$ in turn, replace
    the weighted sum over $v_j\equiv z_j\pmod q$ by integration
    over $[0,X]$ against $du_j/\phi(q)$. With the other six
    coordinates fixed in $[0,X]$, we have
    \begin{equation*}
        \int_0^X\left|\frac{\partial}{\partial u_j}
                 e(t\mathcal Q(u))\right|du_j
        \ll_M |t|X^2=|\beta|.
    \end{equation*}
    By partial summation and \eqref{eq:maj-SW}, each replacement
    costs $O_{M,b,E_{\mathrm{SW}}}(X(1+|\beta|)
    \log^{-E_{\mathrm{SW}}}X)$ for fixed values of the other
    coordinates. Their total mass at every step is $O(X^6)$.
    Thus the inner sum in \eqref{major:s} is
    \begin{equation*}
        \frac{I(t)}{\phi(q)^7}
        +O_{M,b,E_{\mathrm{SW}}}\big(X^7(1+|\beta|)
                \log^{-E_{\mathrm{SW}}}X\big).
    \end{equation*}
    Take $T>2b+d+A_0$ and $E_{\mathrm{SW}}>T+7b+d$.
    Summing over $z$ and using $q^7\le(\log X)^{7b}$, we obtain
    \begin{equation}\label{eq:maj-approx}
        S(r/q+t)=\frac{C(q,r)}{\phi(q)^7}I(t)
               +O_{T,b,d,M}\big(X^7\log^{-T}X\big).
    \end{equation}

    Distinct reduced fractions of denominator at most $Q$ are
    separated by at least $Q^{-2}$ in $\T$. Since $2U/X^2<Q^{-2}$
    for sufficiently large $X$, the major arcs are disjoint and
    have total length $O(Q^2U/X^2)$. Integrating \eqref{eq:maj-approx}
    against $e(-N\alpha)$ and using \eqref{eq:maj-Aq}, we have
    \begin{align*}
        \int_{\mathfrak M}S(\alpha)e(-N\alpha)\,d\alpha
        &=\bigg(\sum_{q\le Q}B_{\mathcal Q,N}(q)\bigg)
             \int_{-U/X^2}^{U/X^2} I(t)e(-Nt)\,dt\\
        &\quad +O_{T,b,d,M}\big(X^5(\log X)^{2b+d-T}\big).
    \end{align*}

    Since $R\ge5$, Lemma~\ref{lem:maj-complete} gives, for
    $0<\eps<1/2$,
    \begin{equation}\label{eq:maj-series-tail}
        \sum_{q>Q}|B_{\mathcal Q,N}(q)|\ll_{M,\eps}Q^{2-R/2+\eps}.
    \end{equation}
    Taking $\eps=1/4$ and applying Lemma~\ref{lem:maj-real}, we obtain
    \begin{align*}
        \sum_{q\le Q}B_{\mathcal Q,N}(q)
          &=\mathfrak S_{\mathcal Q}(N)+O_M(Q^{-1/4}),\\
        \int_{-U/X^2}^{U/X^2} I(t)e(-Nt)\,dt
          &=X^5\sigma_\infty(N/X^2)+O_M(X^5U^{-1/3}).
    \end{align*}
    Both $\mathfrak S_{\mathcal Q}(N)$ and $\sigma_\infty(N/X^2)$
    are bounded uniformly in $N$. By our choices of $b,d,T$,
    \begin{equation*}
        (\log X)^{2b+d-T}+Q^{-1/4}+U^{-1/3}
          \ll (\log X)^{-A_0}.
    \end{equation*}
    Thus, uniformly in $N$,
    \begin{equation}\label{eq:maj-evaluation}
        \int_{\mathfrak M}S(\alpha)e(-N\alpha)\,d\alpha
        =\mathcal B_{\mathcal Q,N}J_{\mathcal Q,N}(X)
         +O_{A_0,\mathcal Q}\big(X^5\log^{-A_0}X\big).
    \end{equation}
    Substituting \eqref{eq:maj-Euler} and \eqref{eq:maj-J-density}
    gives \eqref{eq:maj-result}.
\end{proof}

\section{The outer minor arcs}\label{sec:outer}

On $\mathfrak m_1$ we write $\alpha=r/q+\beta/X^2$, where
$U<|\beta|\le X/q$. We first estimate a mean square at the rational
points $r/q$. To do this we average over the residue class of the
seventh variable as well as over $r$. We shall use the same estimate
in Section~\ref{sec:all-moduli-expanded}.

\subsection{A mean value at rational points}

For $f:\Z/q\Z\to\C$ put
\begin{equation}\label{out:af}
    \mathcal A_f(u,v)=\E_{z\bmod q}\overline{f(z)}f(z+u)e_q(vz).
\end{equation}

\begin{lemma}\label{out:restricted}
    If $d\mid q$ and $m_0=q/d$, then
    \begin{equation*}
        \sum_{\substack{u,v\in\Z/q\Z\\ d\mid u,\ d\mid v}}
              |\mathcal A_f(u,v)|^2
        \le m_0\min\big\{(d,m_0)\|f\|_2^4,\,
                          \|f\|_\infty^2\|f\|_2^2\big\}.
    \end{equation*}
\end{lemma}

\begin{proof}
    Expanding the square and summing over $v$ restricts the two
    variables $z,z'$ to $z\equiv z'\pmod{m_0}$. By Cauchy's
    inequality and symmetry in $z,z'$, the resulting sum is at most
    \begin{equation*}
        \frac{m_0}{q^2}\sum_{\substack{u\bmod q\\ d\mid u}}
        \sum_{\substack{z,z'\bmod q\\ z\equiv z'\pmod{m_0}}}
                     |f(z)|^2|f(z'+u)|^2.
    \end{equation*}
    For fixed $z$ and $w=z'+u$, the congruence
    $dh\equiv w-z\pmod{m_0}$ has at most $(d,m_0)$ solutions
    $h\bmod m_0$, and hence there are at most $(d,m_0)$ choices for
    $u=dh$. This proves the first bound. For the second, replace
    $|f(z'+u)|^2$ by $\|f\|_\infty^2$ and sum over the $d$ choices
    for $z'$ and the $m_0$ choices for $u$.
\end{proof}

We use the decomposition $(x,y,s)$ in \eqref{q}. For
$f=(f_1,\ldots,f_6)$, where $f_j:\Z/q\Z\to\C$, put
\begin{equation}\label{out:vq}
    V_q(f;r,s)=q^{3/2}\E_{x,y\in(\Z/q\Z)^3}
        e_q(r\mathcal Q(x,y,s))\prod_{j=1}^3 f_j(x_j)f_{3+j}(y_j)
\end{equation}
and
\begin{equation}\label{out:jqf}
    \mathcal J_q(f)=\E_{r\in(\Z/q\Z)^\times}\E_{s\bmod q}
                              |V_q(f;r,s)|^2.
\end{equation}

\begin{lemma}\label{out:finite}
    Let $q\ge1$ and put $D(q)=\sum_{d\mid q}(d,q/d)$.
    For any $f_1,\ldots,f_6$ as above, independent of $r$ and $s$,
    we have
    \begin{equation}\label{out:joint-allq}
        \mathcal J_q(f)\ll_{\mathcal Q}\frac1{\phi(q)}
        \min\bigg\{D(q)\prod_{j=1}^6\|f_j\|_2^2,\,
                     \tau(q)\prod_{j=1}^6\|f_j\|_\infty^2\bigg\}.
    \end{equation}
\end{lemma}

\begin{proof}
    Fix $r\in(\Z/q\Z)^\times$. Put $u_j=\overline{f_j}$ and
    $v_j=f_{3+j}$ for $j\in[3]$, and write
    $u(x)=\prod_{j=1}^3u_j(x_j)$ and $v(y)=\prod_{j=1}^3v_j(y_j)$.
    Then
    \begin{equation}\label{out:v}
        V_q(f;r,s)=\langle u,U_{r,s}v\rangle,\qquad
        (U_{r,s}g)(x)=q^{-3/2}\sum_{y\in(\Z/q\Z)^3}
                                     e_q(r\mathcal Q(x,y,s))g(y).
    \end{equation}
    By orthogonality in $y$, the $(x,x')$ entry of
    $U_{r,s}U_{r,s}^*$ has absolute value
    $\1_{2B^T(x-x')=0\bmod q}$, since $(r,q)=1$.
    For $z\in\{0,\ldots,q-1\}^3$, the congruence $2B^Tz\equiv0\pmod q$
    gives $2B^Tz=qk$ with $k\ll_{\mathcal Q}1$. Since $\det B\ne0$,
    each such $k$ admits at most one choice for $z$. Thus by Schur's test,
    \begin{equation}\label{out:norm of uu}
        \|U_{r,s}\|_{\mathrm{op}}^2
        =\|U_{r,s}U_{r,s}^*\|_{\mathrm{op}}
        \le |\{z\in(\Z/q\Z)^3:2B^Tz\equiv0\pmod q\}|
        \ll_{\mathcal Q}1,
    \end{equation}
    where the operator norm is taken on $L^2((\Z/q\Z)^3)$.

    Put $\delta=\det B$ and recall $h,k,a,d$ from \eqref{geom:hkad}.
    Since $\delta B^{-1}=\operatorname{adj}(B)$, the vectors
    $\delta h,\delta k,\delta a,\delta d$ are integral. For
    $b,\xi\in\Z^3$ define the unitary operator
    \begin{equation*}
        (S_r(b,\xi)w)(z)=e_q\big(r\xi^T(2z+b)\big)w(z+b).
    \end{equation*}
    We have $S_r(b,\xi)^t=S_r(tb,t\xi)$ and in particular
    $S_r(b,\xi)^q=1$. Put
    \begin{equation*}
        W_{1,r}=S_r(\delta h,\delta a),\qquad
        W_{2,r}=S_r(-\delta k,\delta d).
    \end{equation*}
    We claim that
    \begin{equation}\label{out:uw-wu}
        W_{1,r}^tU_{r,s}=U_{r,s}W_{2,r}^t
        =e_q\big(r\alpha(2s+\alpha)(l^Th-c)\big)U_{r,s+\alpha},
        \qquad \alpha=\delta t.
    \end{equation}
    Indeed, by $Ah+a=l$ and $B^Th=m$,
    \begin{equation*}
        \mathcal Q(x+\alpha h,y,s)+\alpha a^T(2x+\alpha h)
         =\mathcal Q(x,y,s+\alpha)+\alpha(2s+\alpha)(l^Th-c).
    \end{equation*}
    In the sum for $U_{r,s}W_{2,r}^t$ replace $y$ by $y+\alpha k$.
    Using $Bk=l$, $Ck+d=m$ and $m^Tk=l^Th$, we obtain
    \begin{equation*}
        \mathcal Q(x,y+\alpha k,s)+\alpha d^T(2y+\alpha k)
         =\mathcal Q(x,y,s+\alpha)+\alpha(2s+\alpha)(l^Th-c).
    \end{equation*}
    This proves \eqref{out:uw-wu} for every $q$, since all the
    arguments of $e_q$ are integral.

    For a unitary operator $W$ with $W^q=1$, let $w_\lambda$ denote
    the projection of $w$ onto the $\lambda$-eigenspace of $W$,
    where $\lambda\in\C$ and $\lambda^q=1$. By orthogonality in $t$,
    \begin{equation*}
        L_W(w):=\E_{t\bmod q}|\langle w,W^t w\rangle|^2
        =\E_{t\bmod q}\bigg|\sum_{\lambda^q=1}
                    \lambda^t\|w_\lambda\|_2^2\bigg|^2
        =\sum_{\lambda^q=1}\|w_\lambda\|_2^4.
    \end{equation*}
    Write $u_{r,\lambda}$ and $v_{r,\lambda}$ for the projections
    with respect to $W_{1,r}$ and $W_{2,r}$, respectively. Since
    $W_{1,r}U_{r,s}v_{r,\lambda}=\lambda U_{r,s}v_{r,\lambda}$,
    only equal eigenvalues contribute to the inner product. Hence
    by \eqref{out:v}, \eqref{out:uw-wu} and orthogonality in $t$,
    \begin{equation}\label{out:ev}
        \begin{aligned}
        \E_{t\bmod q}|V_q(f;r,s+\delta t)|^2
        &=\E_{t\bmod q}\bigg|\sum_{\lambda^q=1}
             \lambda^t\langle u_{r,\lambda},U_{r,s}v_{r,\lambda}\rangle\bigg|^2\\
        &=\sum_{\lambda^q=1}|\langle u_{r,\lambda},U_{r,s}v_{r,\lambda}\rangle|^2\\
        &\le\|U_{r,s}\|_{\mathrm{op}}^2
                  L_{W_{1,r}}(u)^{1/2}L_{W_{2,r}}(v)^{1/2},
        \end{aligned}
    \end{equation}
    where we used Cauchy's inequality in $\lambda$ in the last step.

    For each fixed $t$ the map $s\mapsto s+\delta t$ is a translation
    modulo $q$, even when $(\delta,q)>1$. Averaging \eqref{out:ev}
    over $s$ and using \eqref{out:norm of uu}, we obtain by Cauchy's
    inequality in $r$ that
    \begin{equation}\label{out:jf}
        \phi(q)\mathcal J_q(f)\ll_{\mathcal Q}
        \bigg(\sum_{r\in(\Z/q\Z)^\times}L_{W_{1,r}}(u)\bigg)^{1/2}
        \bigg(\sum_{r\in(\Z/q\Z)^\times}L_{W_{2,r}}(v)\bigg)^{1/2}.
    \end{equation}

    We estimate the two sums in \eqref{out:jf} in the same way. Write
    $w(z)=\prod_{j=1}^3w_j(z_j)$ and $W_r=S_r(b,\xi)$, taking
    $(w,b,\xi)$ to be either $(u,\delta h,\delta a)$ or
    $(v,-\delta k,\delta d)$. By \eqref{out:af},
    \begin{equation}\label{out:correlation-average}
        \sum_{r\in(\Z/q\Z)^\times}L_{W_r}(w)
        =\frac1q\sum_{r\in(\Z/q\Z)^\times}\sum_{t\bmod q}
              \prod_{j=1}^3|\mathcal A_{w_j}(tb_j,2rt\xi_j)|^2.
    \end{equation}
    By Lemma~\ref{geom:nonseparation} there is a $j_0\in[3]$ with
    $b_{j_0}\xi_{j_0}\ne0$. For $j\ne j_0$ we use
    $|\mathcal A_{w_j}|\le\|w_j\|_2^2$.

    Fix $g\mid q$ and restrict the sum over $t$ to $(t,q)=g$.
    Both $tb_{j_0}$ and $2rt\xi_{j_0}$ are divisible by $g$. Given their
    values modulo $q$, there are at most $(b_{j_0},q)\le |b_{j_0}|$
    choices for $t$. For each such $t$ there are at most
    $(2t\xi_{j_0},q)\le2|\xi_{j_0}|g$ choices for $r$. Applying
    Lemma~\ref{out:restricted} with $d=g$ and $m_0=q/g$, we obtain
    \begin{align*}
        \frac1q\sum_{r\in(\Z/q\Z)^\times}
            \sum_{\substack{t\bmod q\\ \gcd(t,q)=g}}
            |\mathcal A_{w_{j_0}}(tb_{j_0},2rt\xi_{j_0})|^2
        &\ll_{\mathcal Q}\frac gq
           \sum_{\substack{x,y\bmod q\\ g\mid x,\ g\mid y}}
                       |\mathcal A_{w_{j_0}}(x,y)|^2\\
        &\le\min\big\{(g,q/g)\|w_{j_0}\|_2^4,\,
                         \|w_{j_0}\|_\infty^2\|w_{j_0}\|_2^2\big\}.
    \end{align*}
    Summing over $g\mid q$ in \eqref{out:correlation-average}
    and using $\|w_j\|_2\le\|w_j\|_\infty$ gives
    \begin{equation*}
        \sum_{r\in(\Z/q\Z)^\times}L_{W_r}(w)
        \ll_{\mathcal Q}\min\bigg\{D(q)\prod_{j=1}^3\|w_j\|_2^4,\,
                     \tau(q)\prod_{j=1}^3\|w_j\|_\infty^4\bigg\}.
    \end{equation*}
    Applying this to $u$ and $v$ in \eqref{out:jf} proves
    \eqref{out:joint-allq}.
\end{proof}

\subsection{Integration over \texorpdfstring{$\mathfrak m_1$}{the outer minor arcs}}

Let $\omega:\Z\to\C$ be supported in $[-X,X]$ and put
\begin{equation*}
    S_\omega(\alpha)=\sum_{z\in\Z^7}e(\alpha\mathcal Q(z))
                       \prod_{j=1}^7\omega(z_j),\qquad
    \Omega=\sum_{n\in\Z}|\omega(n)|^2.
\end{equation*}
Throughout this subsection we take $1\le q\le X$ and
$1\le|\beta|\le X/q$. Write $\varepsilon=\operatorname{sgn}(\beta)$
and $Y=X/(q|\beta|^{1/2})$, so that $Y\ge|\beta|^{1/2}\ge1$.
We divide the real line into the intervals
\begin{equation*}
    I_k=\left[\frac{kX}{|\beta|^{1/2}},\frac{(k+1)X}{|\beta|^{1/2}}\right),
    \qquad k\in\Z.
\end{equation*}
For $\xi\in\R$ and $m\in\Z/q\Z$ put
\begin{equation*}
    S_k(\xi,m)=\frac1Y
    \sum_{\substack{n\in I_k\cap\Z\\ n\equiv m\pmod q}}
       \omega(n)e\bigg(\frac{\xi n|\beta|^{1/2}}{X}\bigg),
\end{equation*}
and write
\begin{equation}\label{out:Omega}
    \Omega_k=\frac{|\beta|^{1/2}}{X}\sum_{n\in I_k\cap\Z}|\omega(n)|^2,
    \qquad b_k(\xi)=\|S_k(\xi,\cdot)\|_2 .
\end{equation}
Each residue class modulo $q$ contains at most $Y+1$ integers in
$I_k$. Hence by Cauchy's inequality,
\begin{equation}\label{out:block-mass}
    b_k(\xi)^2\ll\Omega_k,\qquad
    \sum_{k\in\Z}\Omega_k=\frac{|\beta|^{1/2}}{X}\Omega .
\end{equation}

For $\mathbf k=(k_1,\ldots,k_7)\in\Z^7$ put
$B_{\mathbf k}=I_{k_1}\times\cdots\times I_{k_7}$. If $z\in B_{\mathbf k}$,
write
\begin{equation}\label{out:k}
    z=\frac{X}{|\beta|^{1/2}}(\mathbf k+z'),\qquad z'\in[0,1)^7 .
\end{equation}
The linear term in $\varepsilon\mathcal Q(\mathbf k+z')$ is
$2\varepsilon(M\mathbf k)\cdot z'$. We shall need the following
estimate as one of the coordinates of $M\mathbf k$ varies.

\begin{lemma}\label{out:bk}
    Let $\mathcal I_0$ be an interval of at most $C_1|\beta|^{1/2}$
    consecutive integers. Uniformly for $k\in\Z$ and $\theta\in\R$, we have
    \begin{equation}\label{out:sampling}
        \sum_{\ell\in\mathcal I_0} b_k(2\varepsilon\ell+\theta)^2
        \ll_{C_1}\Omega_k .
    \end{equation}
\end{lemma}
\begin{proof}
    For each $m\bmod q$ choose a representative and write $n=m+qt$.
    Put
    \begin{equation*}
        c_{m,t}=\omega(m+qt)\1_{m+qt\in I_k},
        \qquad \xi_\ell=\frac{2\varepsilon\ell+\theta}{Y}.
    \end{equation*}
    Taking absolute values in the definition of $S_k$, we get
    \begin{equation*}
        |S_k(2\varepsilon\ell+\theta,m)|
        =\frac1Y\bigg|\sum_{t\in\Z}c_{m,t}e(t\xi_\ell)\bigg|.
    \end{equation*}
    Squaring and averaging over $m$ gives
    \begin{equation}\label{out:lhs}
        \sum_{\ell\in\mathcal I_0}b_k(2\varepsilon\ell+\theta)^2
        =\frac1{qY^2}\sum_{m\bmod q}\sum_{\ell\in\mathcal I_0}
          \bigg|\sum_{t\in\Z}c_{m,t}e(t\xi_\ell)\bigg|^2 .
    \end{equation}

    For fixed $m$, the coefficients $c_{m,t}$ are supported on at
    most $Y+1$ consecutive integers. The real numbers $\xi_\ell$ lie
    in an interval of length at most $2C_1|\beta|^{1/2}/Y\le2C_1$.
    Divide this interval into $O_{C_1}(1)$ intervals of length at
    most $1/2$. Within each of them the distance in $\T$ between
    distinct frequencies is their distance in $\R$, which is at
    least $2/Y$. Applying the large sieve inequality on each interval
    with spacing $\rho=\min\{1/2,2/Y\}$, we obtain
    \begin{equation*}
        \sum_{\ell\in\mathcal I_0}
            \bigg|\sum_t c_{m,t}e(t\xi_\ell)\bigg|^2
        \ll_{C_1}(Y+1+\rho^{-1})\sum_t|c_{m,t}|^2
        \ll_{C_1}Y\sum_t|c_{m,t}|^2.
    \end{equation*}
    Summing over $m$ in \eqref{out:lhs}, we conclude that
    \begin{equation*}
        \sum_{\ell\in\mathcal I_0}b_k(2\varepsilon\ell+\theta)^2
        \ll_{C_1}\frac1{qY}\sum_{m\bmod q}\sum_t|c_{m,t}|^2
        =\frac{|\beta|^{1/2}}{X}\sum_{n\in I_k\cap\Z}|\omega(n)|^2
        =\Omega_k .\qedhere
    \end{equation*}
\end{proof}

\begin{lemma}\label{out:product of bk}
    We have
    \begin{equation*}
        \sup_{\eta\in\R^7}\sum_{\mathbf k\in\Z^7}
        \prod_{j=1}^7 b_{k_j}\bigl(2\varepsilon(M\mathbf k)_j+\eta_j\bigr)
        \ll_{\mathcal Q}\frac{|\beta|^2\Omega^{7/2}}{X^{7/2}} .
    \end{equation*}
\end{lemma}
\begin{proof}
    Put $\mathcal K=\{k\in\Z:I_k\cap[-X,X]\ne\varnothing\}$.
    This is an interval of $O(|\beta|^{1/2})$ consecutive integers.
    Since $b_k$ vanishes unless $I_k$ meets the support of $\omega$,
    we may restrict the sum to $\mathbf k\in\mathcal K^7$.

    Fix $\eta\in\R^7$ and write $\mathbf k=(x,y,s)$ with
    $x,y\in\mathcal K^3$ and $s=k_7\in\mathcal K$. Put
    \begin{equation*}
        P_x(\mathbf k)=\prod_{j=1}^3 b_{k_j}\bigl(2\varepsilon(M\mathbf k)_j+\eta_j\bigr),
        \qquad
        P_y(\mathbf k)=\prod_{j=4}^6 b_{k_j}\bigl(2\varepsilon(M\mathbf k)_j+\eta_j\bigr).
    \end{equation*}
    For fixed $x,s$ let $\theta_j=2\varepsilon(Ax+sl)_j+\eta_j$
    for $1\le j\le3$. By \eqref{geom:blocks},
    \begin{equation}
        \sum_{y\in\mathcal K^3}P_x(\mathbf k)^2
        =\sum_{y\in\mathcal K^3}\prod_{j=1}^3
          b_{k_j}\bigl(2\varepsilon(By)_j+\theta_j\bigr)^2 .
    \end{equation}
    Since $\det B\ne0$, the vectors $By$ are distinct. Their $j$th
    coordinates lie in an interval $\mathcal I_j$ of
    $O_{\mathcal Q}(|\beta|^{1/2})$ consecutive integers.
    Extending the sum to $\mathcal I_1\times\mathcal I_2\times\mathcal I_3$
    and applying Lemma~\ref{out:bk} in each coordinate, we get
    \begin{equation}
        \sum_{y\in\mathcal K^3}P_x(\mathbf k)^2
        \le\prod_{j=1}^3\sum_{\ell\in\mathcal I_j}
             b_{k_j}(2\varepsilon\ell+\theta_j)^2
        \ll_{\mathcal Q}\prod_{j=1}^3\Omega_{k_j}.
    \end{equation}
    Summing over $x$ and using \eqref{out:block-mass} gives
    \begin{equation}\label{out:Px-square}
        \sum_{x,y\in\mathcal K^3}P_x(\mathbf k)^2
        \ll_{\mathcal Q}\bigg(\frac{|\beta|^{1/2}\Omega}{X}\bigg)^3 .
    \end{equation}
    Fixing $y,s$ instead and using the injectivity of $x\mapsto B^Tx$,
    we obtain in the same way
    \begin{equation}\label{out:Py-square}
        \sum_{x,y\in\mathcal K^3}P_y(\mathbf k)^2
        \ll_{\mathcal Q}\bigg(\frac{|\beta|^{1/2}\Omega}{X}\bigg)^3 .
    \end{equation}
    Thus by Cauchy's inequality, uniformly in $s$ and $\eta$,
    \begin{equation}\label{out:xy}
        \sum_{x,y\in\mathcal K^3}P_x(\mathbf k)P_y(\mathbf k)
        \ll_{\mathcal Q}\bigg(\frac{|\beta|^{1/2}\Omega}{X}\bigg)^3 .
    \end{equation}
    For the seventh factor we use \eqref{out:block-mass} to get
    \begin{equation}\label{out:bk7}
        b_{k_7}\bigl(2\varepsilon(M\mathbf k)_7+\eta_7\bigr)
        \ll\Omega_{k_7}^{1/2}.
    \end{equation}
    A further application of Cauchy's inequality gives
    \begin{equation}\label{out:k7}
        \sum_{s\in\mathcal K}\Omega_s^{1/2}
        \le|\mathcal K|^{1/2}\bigg(\sum_{s\in\mathcal K}\Omega_s\bigg)^{1/2}
        \ll|\beta|^{1/4}\bigg(\frac{|\beta|^{1/2}\Omega}{X}\bigg)^{1/2}.
    \end{equation}
    Combining \eqref{out:xy}--\eqref{out:k7}, we have
    \begin{equation}\label{out:block-total}
        \sum_{\mathbf k\in\Z^7}\prod_{j=1}^7
           b_{k_j}\bigl(2\varepsilon(M\mathbf k)_j+\eta_j\bigr)
        \ll_{\mathcal Q}|\beta|^{1/4}
             \bigg(\frac{|\beta|^{1/2}\Omega}{X}\bigg)^{7/2}
        =\frac{|\beta|^2\Omega^{7/2}}{X^{7/2}}.
    \end{equation}
    This proves the lemma since the bound is independent of $\eta$.
\end{proof}

\begin{lemma}\label{out:realshift}
    For $1\le|\beta|\le X/q$ we have
    \begin{equation}\label{out:shiftbound}
        \sum_{r\in(\Z/q\Z)^\times}
        \bigg|S_\omega\bigg(\frac rq+\frac{\beta}{X^2}\bigg)\bigg|
        \ll_{\mathcal Q}\frac{D(q)^{1/2}}q
             X^{7/2}|\beta|^{-3/2}\Omega^{7/2}.
    \end{equation}
\end{lemma}
\begin{proof}
    Let $S_{\omega,\mathbf k}(\alpha)$ denote the contribution to
    $S_\omega(\alpha)$ from $z\in B_{\mathbf k}$. By \eqref{out:k},
    \begin{equation}\label{out:box-phase}
        \frac{\beta}{X^2}\mathcal Q(z)
        =\varepsilon\bigl(\mathcal Q(\mathbf k)+2(M\mathbf k)\cdot z'
                           +\mathcal Q(z')\bigr).
    \end{equation}
    Fix $\psi\in C_c^\infty(\R^7)$ equal to one on $[0,1]^7$ and put
    $\psi_\varepsilon(y)=\psi(y)e(\varepsilon\mathcal Q(y))$. We use
    $\widehat f(\eta)=\int_{\R^7} f(y)e(-\eta\cdot y)\,dy$.
    Since $\varepsilon=\pm1$ and $\psi_\varepsilon$ is smooth and
    compactly supported, we have
    \begin{equation}\label{out:l1}
        \|\widehat\psi_\varepsilon\|_{L^1(\R^7)}\ll_{\mathcal Q}1.
    \end{equation}
    By Fourier inversion, for $z'\in[0,1)^7$,
    \begin{equation}\label{out:qw}
        e(\varepsilon\mathcal Q(z'))
        =\int_{\R^7}\widehat\psi_\varepsilon(\eta)e(\eta\cdot z')\,d\eta .
    \end{equation}

    For fixed $\mathbf k,\eta$ put
    \begin{equation*}
        \xi_j=2\varepsilon(M\mathbf k)_j+\eta_j,\qquad
        f_j(u)=S_{k_j}(\xi_j,u),\qquad 1\le j\le7.
    \end{equation*}
    Substituting $z'=|\beta|^{1/2}z/X-\mathbf k$ in
    \eqref{out:box-phase} and using \eqref{out:qw}, we obtain
    \begin{equation*}
        e\bigg(\frac{\beta}{X^2}\mathcal Q(z)\bigg)
        =\int_{\R^7}\kappa_{\mathbf k}(\eta)
            \prod_{j=1}^7 e\bigg(\frac{\xi_j z_j|\beta|^{1/2}}{X}\bigg)\,d\eta ,
    \end{equation*}
    where $\kappa_{\mathbf k}(\eta)=\widehat\psi_\varepsilon(\eta)
    e(-\varepsilon\mathcal Q(\mathbf k)-\eta\cdot\mathbf k)$.
    Grouping the $z_j$ by their residue classes modulo $q$ gives
    \begin{equation*}
        S_{\omega,\mathbf k}\bigg(\frac rq+\frac{\beta}{X^2}\bigg)
        =Y^7\int_{\R^7}\kappa_{\mathbf k}(\eta)
           \sum_{m\in(\Z/q\Z)^7}e_q(r\mathcal Q(m))
           \prod_{j=1}^7 f_j(m_j)\,d\eta .
    \end{equation*}
    Separating the seventh variable and recalling \eqref{out:vq},
    we have
    \begin{equation}\label{out:sk}
        S_{\omega,\mathbf k}\bigg(\frac rq+\frac{\beta}{X^2}\bigg)
        =\bigg(\frac{X}{|\beta|^{1/2}}\bigg)^7q^{-3/2}
          \int_{\R^7}\kappa_{\mathbf k}(\eta)
          \E_{s\bmod q}f_7(s)V_q(f_1,\ldots,f_6;r,s)\,d\eta .
    \end{equation}

    For fixed $\mathbf k,\eta$ the $f_j$ are independent of $r$ and $s$.
    By Cauchy's inequality in $s$ and then in $r$, followed by the
    first bound in Lemma~\ref{out:finite}, we get
    \begin{align*}
        \E_{r\in(\Z/q\Z)^\times}
        \big|\E_{s\bmod q}f_7(s)V_q(f_1,\ldots,f_6;r,s)\big|
        &\le b_{k_7}(\xi_7)\mathcal J_q(f_1,\ldots,f_6)^{1/2}\\*
        &\ll_{\mathcal Q}\frac{D(q)^{1/2}}{\phi(q)^{1/2}}
                 \prod_{j=1}^7 b_{k_j}(\xi_j),
    \end{align*}
    where $\mathcal J_q$ is defined in \eqref{out:jqf}.
    Since $|\kappa_{\mathbf k}(\eta)|=|\widehat\psi_\varepsilon(\eta)|$,
    we may sum over the boxes inside the integral in \eqref{out:sk}
    after taking absolute values. Using \eqref{out:l1} and
    $q^{-3/2}\phi(q)^{1/2}\le q^{-1}$, we obtain
    \begin{equation}\label{out:box-sum}
        \begin{aligned}
        &\sum_{r\in(\Z/q\Z)^\times}
           \bigg|S_\omega\bigg(\frac rq+\frac{\beta}{X^2}\bigg)\bigg|\\
        &\qquad\ll_{\mathcal Q}
          \frac{D(q)^{1/2}}q\bigg(\frac{X}{|\beta|^{1/2}}\bigg)^7
          \sup_{\eta\in\R^7}\sum_{\mathbf k\in\Z^7}
             \prod_{j=1}^7 b_{k_j}\bigl(2\varepsilon(M\mathbf k)_j+\eta_j\bigr).
        \end{aligned}
    \end{equation}
    By Lemma~\ref{out:product of bk}, the right hand side is
    \begin{equation*}
        \ll_{\mathcal Q}\frac{D(q)^{1/2}}q
           \bigg(\frac{X}{|\beta|^{1/2}}\bigg)^7
           \frac{|\beta|^2\Omega^{7/2}}{X^{7/2}}
        =\frac{D(q)^{1/2}}q X^{7/2}|\beta|^{-3/2}\Omega^{7/2}.
    \end{equation*}
    This proves \eqref{out:shiftbound}.
\end{proof}

\begin{proof}[Proof of Proposition~\ref{circ:m1}]
    Take $\omega=\vartheta\1_{[X]}$, so that $S_\omega=S$ and
    $\Omega\ll X\log X$ by Chebyshev's estimate.
    Since $D(q)^{1/2}\le\sum_{d\mid q}(d,q/d)^{1/2}$, writing
    $g=(d,q/d)$, $d=ga$ and $q/d=gb$, we have
    \begin{equation*}
        \sum_{q\le X}\frac{D(q)^{1/2}}q
        \le\sum_{g^2ab\le X}\frac1{g^{3/2}ab}\ll(\log X)^2.
    \end{equation*}
    Integrating \eqref{out:shiftbound} over $U<|\beta|\le X/q$
    and summing over $q$, we obtain
    \begin{equation}\label{out:integrated}
        \begin{aligned}
        \int_{\mathfrak m_1}|S(\alpha)|\,d\alpha
        &\le X^{-2}\sum_{q\le X}\sum_{r\in(\Z/q\Z)^\times}
            \int_{U<|\beta|\le X/q}
            \bigg|S\bigg(\frac rq+\frac{\beta}{X^2}\bigg)\bigg|\,d\beta\\
        &\ll_{\mathcal Q}X^{-2}X^{7/2}(X\log X)^{7/2}
            \sum_{q\le X}\frac{D(q)^{1/2}}q
            \int_U^\infty\beta^{-3/2}\,d\beta\\
        &\ll_{\mathcal Q} X^5(\log X)^{11/2-d/2}
         \ll_{A_0,\mathcal Q} X^5(\log X)^{-A_0},
        \end{aligned}
    \end{equation}
    since $U=(\log X)^d$ and $d>3A_0+12$.
\end{proof}

\section{Reduction of the narrow arcs}\label{sec:narrow-reduction}

For $\alpha\in\mathfrak m_2$ we write
\begin{equation*}
    \alpha=\frac rq+\frac{\beta}{X^2},\qquad
    (r,q)=1,\quad Q<q\le X,\quad |\beta|\le\min\{U,X/q\}.
\end{equation*}
We first separate the factor $e(\beta\mathcal Q(z)/X^2)$ by Fourier
inversion. This leads us to consider the following sums over residue
classes. For $1\le q\le X$, $\xi\in\R$ and $u\in\Z/q\Z$, put
\begin{equation}\label{eq:prime-fold-expanded}
    f_{q,\xi}(u)=\frac qX
       \sum_{\substack{1\le n\le X\\ n\equiv u\pmod q}}
           \vartheta(n)e(\xi n/X).
\end{equation}
Each residue class contains at most $2X/q$ integers in $[X]$.
Hence by Cauchy's inequality and Chebyshev's estimate,
\begin{equation}\label{eq:raw-fold-norms-expanded}
    \|f_{q,\xi}\|_\infty\ll\log X,\qquad
    \|f_{q,\xi}\|_2^2\le\frac2X\sum_{n=1}^X\vartheta(n)^2
       \ll\log X.
\end{equation}

For $F_1,\ldots,F_7:\Z/q\Z\to\C$ put
\begin{equation}\label{eq:narrow-Tq}
    T_q(F_1,\ldots,F_7;r)
    =\E_{z\in(\Z/q\Z)^7}e_q(r\mathcal Q(z))\prod_{j=1}^7F_j(z_j).
\end{equation}
For $\boldsymbol\xi=(\xi_1,\ldots,\xi_7)\in\R^7$ we write
$T_{q,\boldsymbol\xi}(r)$ for this sum with $F_j=f_{q,\xi_j}$.
Separating the seventh variable as in \eqref{out:vq}, we have
\begin{equation}\label{eq:narrow-T-V}
    T_q(F_1,\ldots,F_7;r)
    =q^{-3/2}\E_{s\in\Z/q\Z}F_7(s)V_q(F_1,\ldots,F_6;r,s).
\end{equation}
Applying Cauchy's inequality in $s$ and summing over $r$, we obtain
from \eqref{out:jqf} that
\begin{equation}\label{eq:seventh-cauchy}
    \sum_{r\in(\Z/q\Z)^\times}|T_q(F_1,\ldots,F_7;r)|^2
    \le \frac{\phi(q)}{q^3}\|F_7\|_2^2\mathcal J_q(F_1,\ldots,F_6).
\end{equation}

Put $\mathcal I_H=\{q\in\Z:H<q\le\min(2H,X)\}$.
We shall deduce the following proposition from an estimate for the
sum of $\mathcal J_q$ over $q\in\mathcal I_H$ in
Section~\ref{sec:all-moduli-expanded}.

\begin{proposition}\label{prop:narrow-shell}
    For every $E>0$ there exists $C_E>0$ such that, for
    $(\log X)^{C_E}\le H\le X$, we have
    \begin{equation}\label{eq:narrow-shell-target}
        \sup_{\boldsymbol\xi\in\R^7}
        \sum_{q\in\mathcal I_H}\sum_{r\in(\Z/q\Z)^\times}
           |T_{q,\boldsymbol\xi}(r)|
        \ll_{E,\mathcal Q}(\log X)^{-E}.
    \end{equation}
\end{proposition}

\begin{proof}[Proof of Proposition~\ref{circ:m2} assuming Proposition~\ref{prop:narrow-shell}]
    Take $\psi\in C_c^\infty(\R^7)$ equal to $1$ on $[0,1]^7$ and put
    $\psi_\beta(y)=\psi(y)e(\beta\mathcal Q(y))$. For $z\in[X]^7$
    we have $e(\beta\mathcal Q(z)/X^2)=\psi_\beta(z/X)$.
    By Fourier inversion it suffices to evaluate, for fixed
    $\boldsymbol\xi\in\R^7$, the sum
    \begin{align*}
        &\sum_{z\in[X]^7}e_q(r\mathcal Q(z))
            \prod_{j=1}^7\vartheta(z_j)e(\xi_jz_j/X)\\
        &\qquad=\bigg(\frac Xq\bigg)^7
            \sum_{u\in(\Z/q\Z)^7}e_q(r\mathcal Q(u))
                \prod_{j=1}^7 f_{q,\xi_j}(u_j)
         = X^7 T_{q,\boldsymbol\xi}(r),
    \end{align*}
    where we have grouped the $z_j$ according to their residue
    classes modulo $q$. Thus
    \begin{equation}\label{eq:narrow-Fourier}
        S\bigg(\frac rq+\frac{\beta}{X^2}\bigg)
        =X^7\int_{\R^7}\widehat{\psi_\beta}(\boldsymbol\xi)
             T_{q,\boldsymbol\xi}(r)\,d\boldsymbol\xi .
    \end{equation}
    Since $(1+|\boldsymbol\xi|^2)^{-4}$ is integrable on $\R^7$,
    Cauchy's inequality and Plancherel's identity give
    \begin{equation}\label{eq:narrow-Fourier-mass}
        \|\widehat{\psi_\beta}\|_1
        \ll\bigg(\sum_{|\nu|\le4}\|\partial^\nu\psi_\beta\|_2^2\bigg)^{1/2}
        \ll_{\mathcal Q}(1+|\beta|)^4.
    \end{equation}

    In \eqref{eq:narrow-Fourier} we take absolute values and extend
    the range of $\beta$ to $[-U,U]$ for each $q$. Since
    $d\alpha=X^{-2}\,d\beta$, we obtain
    \begin{equation*}
        \int_{\mathfrak m_2}|S(\alpha)|\,d\alpha
        \le X^5\int_{-U}^U\int_{\R^7}
         |\widehat{\psi_\beta}(\boldsymbol\xi)|
         \sum_{Q<q\le X}\sum_{r\in(\Z/q\Z)^\times}
             |T_{q,\boldsymbol\xi}(r)|\,d\boldsymbol\xi\,d\beta .
    \end{equation*}
    The factor $\widehat{\psi_\beta}(\boldsymbol\xi)$ is independent
    of $q$ and $r$. Thus for fixed $\beta,\boldsymbol\xi$ we can sum
    over $q,r$ before integrating. If $Q\ge(\log X)^{C_E}$, we apply
    \eqref{eq:narrow-shell-target} on each of the
    $O(\log X)$ intervals $\mathcal I_{2^jQ}$, $j\ge0$, with $2^jQ<X$.
    Integrating first in $\boldsymbol\xi$ and using
    \eqref{eq:narrow-Fourier-mass}, we obtain
    \begin{equation}\label{eq:narrow-arc-reduction}
        \int_{\mathfrak m_2}|S(\alpha)|\,d\alpha
        \ll_{E,\mathcal Q}X^5(1+U)^5(\log X)^{1-E}.
    \end{equation}
    Taking $E>A_0+5d+2$ and $b>\max\{C_E,4A_0+4\}$ gives the
    required bound, since $U=(\log X)^d$ and $Q=(\log X)^b$.
\end{proof}

\section{A difference estimate for five correlations}\label{sec:finite-incidence}

We now estimate $\mathcal J_q(f)$ for good squarefree $q$.
Fix $i$ as in \eqref{geom:support} and put $J=[6]\setminus\{i\}$.
We shall use the forms
\begin{equation*}
    L_a(t)=(Gt)_a,\qquad N_a(t)=(C_5Gt)_a,\qquad a\in J,
\end{equation*}
defined in \eqref{geom:q3}. By Lemma~\ref{geom:good-independence}
the coefficient matrix of any three of these ten forms is invertible
modulo $q$.

\subsection{Reduction to five correlations}

For $g,h:\Z/q\Z\to\C$ put
\begin{equation}\label{fin:cross-ambiguity}
    \mathcal A_{g,h}(u,v)
       =\E_{x\in\Z/q\Z}\overline{g(x)}h(x+u)e_q(vx).
\end{equation}
Thus $\mathcal A_{g,g}=\mathcal A_g$ in the notation of \eqref{out:af}.

\begin{lemma}\label{fin:ambiguity-norms}
    For any $q\ge1$ and $g,h:\Z/q\Z\to\C$, we have
    \begin{equation}\label{fin:ambiguity-interpolation}
        \|\mathcal A_{g,h}\|_{5/2}
        \le q^{-2/5}(\|g\|_2\|h\|_2)^{3/5}
                    (\|g\|_{U^3}\|h\|_{U^3})^{2/5},
    \end{equation}
    where the norm on the left is taken with respect to the uniform
    probability measure on $(\Z/q\Z)^2$.
\end{lemma}

\begin{proof}
    Orthogonality in $v$, followed by averaging over $u$, gives
    \begin{equation*}
        q\|\mathcal A_{g,h}\|_2^2
        =\E_{x,u\in\Z/q\Z}|g(x)|^2|h(x+u)|^2
        =\|g\|_2^2\|h\|_2^2.
    \end{equation*}
    For the fourth moment put
    \begin{equation*}
        \Delta_{b,c}g=\E_{x\in\Z/q\Z}
           g(x)\overline{g(x+b)g(x+c)}g(x+b+c).
    \end{equation*}
    Expanding $|\mathcal A_{g,h}(u,v)|^4$ and averaging over $v$
    leaves the four arguments $x,x+b,x+c,x+b+c$.
    For fixed $b,c$, the variables $x$ and $x+u$ run independently
    over $\Z/q\Z$ as we average over $x,u$. Hence
    \begin{equation*}
        q\|\mathcal A_{g,h}\|_4^4
        =\E_{b,c\in\Z/q\Z}\overline{\Delta_{b,c}g}\Delta_{b,c}h
        \le\|g\|_{U^3}^4\|h\|_{U^3}^4,
    \end{equation*}
    by Cauchy's inequality and the identity
    $\E_{b,c}|\Delta_{b,c}g|^2=\|g\|_{U^3}^8$ from
    \eqref{eq:gowers-definition}. Applying H\"older's inequality
    in the form
    $\|\mathcal A_{g,h}\|_{5/2}\le
    \|\mathcal A_{g,h}\|_2^{3/5}\|\mathcal A_{g,h}\|_4^{2/5}$
    proves \eqref{fin:ambiguity-interpolation}.
\end{proof}

\begin{lemma}\label{fin:positive-reduction}
    Let $q$ be good and squarefree. For $f=(f_1,\ldots,f_6)$ with
    $f_j:\Z/q\Z\to\C$, put
    \begin{equation}\label{fin:Pplus}
        P_q^+(f)=\frac{\|f_i\|_2^2}{q}
        \E_{r\in\Z/q\Z}\E_{t\in(\Z/q\Z)^3}
        \1_{(r,q)=1}\prod_{a\in J}|\mathcal A_{f_a}(L_a(t),2rN_a(t))|.
    \end{equation}
    Then
    \begin{equation}\label{fin:J-P}
        \mathcal J_q(f)\le\frac{q^3}{\phi(q)}P_q^+(f).
    \end{equation}
\end{lemma}

\begin{proof}
    Fix $r\in(\Z/q\Z)^\times$. Write $w=z_i$ and
    $\mathbf w=(w_a)_{a\in J}=(z_a)_{a\in J}$. In this $5+1+1$
    decomposition we have
    \begin{equation}\label{fin:five-one-one}
        \mathcal Q(\mathbf w,w,s)=\mathbf w^TC_5\mathbf w
        +2wM_{i,J}\mathbf w+2sM_{7,J}\mathbf w+c_iw^2+2c_{i,7}ws+cs^2,
    \end{equation}
    where $C_5=M_{J,J}$ as in \eqref{geom:B2}, $c_i=M_{ii}$ and
    $c_{i,7}=M_{i7}$. Put
    \begin{equation*}
        H_r(w,s)=\E_{\mathbf w\in(\Z/q\Z)^J}
          e_q(r\mathcal Q(\mathbf w,w,s))\prod_{a\in J}f_a(w_a).
    \end{equation*}
    By \eqref{out:vq},
    $V_q(f;r,s)=q^{3/2}\E_{w\in\Z/q\Z}f_i(w)H_r(w,s)$.
    Cauchy's inequality in $w$, followed by averaging over $s$, gives
    \begin{equation}\label{fin:cauchy-H}
        \E_{s\in\Z/q\Z}|V_q(f;r,s)|^2
        \le q^3\|f_i\|_2^2\E_{w,s\in\Z/q\Z}|H_r(w,s)|^2.
    \end{equation}

    In the expansion of $|H_r(w,s)|^2$ write the two vectors as
    $\mathbf w+h$ and $\mathbf w$. By the symmetry of $C_5$,
    \begin{equation*}
        \mathcal Q(\mathbf w+h,w,s)-\mathcal Q(\mathbf w,w,s)
        =2wM_{i,J}h+2sM_{7,J}h+2\mathbf w^TC_5h+h^TC_5h.
    \end{equation*}
    Since $2\in\cP_M$ and $q$ is good, $q$ is odd. Thus $2r$ is a
    unit modulo $q$, and orthogonality in $w$ and $s$ gives
    \begin{equation*}
        \E_{w,s\in\Z/q\Z} e_q(2rwM_{i,J}h+2rsM_{7,J}h)
        =\1_{M_{i,J}h=0}\1_{M_{7,J}h=0}=\1_{B_2h=0}.
    \end{equation*}
    The remaining average over $\mathbf w$ factors into five sums
    since $\mathbf w^TC_5h=\sum_{a\in J}w_a(C_5h)_a$. We obtain
    \begin{equation*}
        \E_{w,s\in\Z/q\Z}|H_r(w,s)|^2
        =\E_{h\in(\Z/q\Z)^J}\1_{B_2h=0}e_q(rh^TC_5h)
            \prod_{a\in J}\mathcal A_{f_a}(h_a,2r(C_5h)_a).
    \end{equation*}

    By \eqref{geom:chart-ring} the map $t\mapsto Gt$ is a bijection
    from $(\Z/q\Z)^3$ onto $V(q)=\ker B_2$. Thus for every function
    $F$ on $(\Z/q\Z)^J$ we have
    \begin{equation*}
        \E_{h\in(\Z/q\Z)^J}\1_{B_2h=0}F(h)
        =q^{-2}\E_{t\in(\Z/q\Z)^3}F(Gt).
    \end{equation*}
    Taking absolute values and recalling \eqref{geom:q3}, we deduce
    from \eqref{fin:cauchy-H} that
    \begin{equation*}
        \E_{s\in\Z/q\Z}|V_q(f;r,s)|^2
        \le q\|f_i\|_2^2\E_{t\in(\Z/q\Z)^3}
        \prod_{a\in J}|\mathcal A_{f_a}(L_a(t),2rN_a(t))|.
    \end{equation*}
    There are $\phi(q)$ units among the $q$ residue classes.
    Thus averaging over the units $r$ and using \eqref{fin:Pplus},
    we obtain
    \begin{align*}
        \mathcal J_q(f)&\le\frac{q^2\|f_i\|_2^2}{\phi(q)}
        \E_{r\in\Z/q\Z}\1_{(r,q)=1}\E_{t\in(\Z/q\Z)^3}
        \prod_{a\in J}|\mathcal A_{f_a}(L_a(t),2rN_a(t))|\\*
        &=\frac{q^3}{\phi(q)}P_q^+(f).
        \qedhere
    \end{align*}
\end{proof}

\subsection{Regular directions}

Fix a good prime $p$. We first consider the average in \eqref{fin:Pplus}
with $q=p$. For $r\in\F_p^\times$ and $t\in\F_p^3$, put
\begin{equation*}
    F_a(r,t)=(L_a(t),2rN_a(t)),\qquad a\in J.
\end{equation*}
We shall see when the values of $F_a(r,t)$ and $F_b(r,t)$ determine
$r$ and $t$.

For distinct $a,b\in J$, the forms $L_a$ and $L_b$ are linearly
independent by Lemma~\ref{geom:good-independence}. Choose
$0\ne v_{ab}\in\ker L_a\cap\ker L_b$ and put
\begin{equation*}
    E_{ab}=N_a(v_{ab})N_b-N_b(v_{ab})N_a.
\end{equation*}
If $N_a(v_{ab})=0$, then the three forms $L_a,L_b,N_a$ vanish at
the nonzero vector $v_{ab}$, contrary to \mbox{Lemma}~\ref{geom:good-independence}.
Similarly, $N_b(v_{ab})\ne0$. Since $N_a$ and $N_b$ are linearly
independent, $E_{ab}$ is a \mbox{nonzero} linear form.

Suppose that $F_a(r,t)=(u_a,v_a)$ and $F_b(r,t)=(u_b,v_b)$.
Fix a solution $t_0$ of $L_a(t_0)=u_a$, $L_b(t_0)=u_b$.
Then $t=t_0+sv_{ab}$ for some $s\in\F_p$. Substituting this in
the remaining two equations, we have
\begin{equation*}
    \begin{pmatrix}
        N_a(t_0)&N_a(v_{ab})\\
        N_b(t_0)&N_b(v_{ab})
    \end{pmatrix}
    \binom{r}{rs}=\frac12\binom{v_a}{v_b}.
\end{equation*}
Here $p\ne2$ since $p$ is good. The determinant of the above matrix
is $-E_{ab}(t_0)=-E_{ab}(t)$, since $E_{ab}(v_{ab})=0$.
Thus, if $E_{ab}(t)\ne0$, we obtain $r$ and $rs$ uniquely.
As $r\ne0$, this also determines $s$ and hence $t$.

For $0\ne t\in\F_p^3$, define a graph on $J$ by joining $a$ to $b$
if $E_{ab}(t)\ne0$. This condition is independent of the choice of
$v_{ab}$, since $\ker L_a\cap\ker L_b$ has dimension one.
We say that $t$ is \emph{regular} if the graph has no isolated vertex
and no three vertices are pairwise nonadjacent. Otherwise we say that
$t$ is \emph{exceptional}.

We now show that the exceptional $t$ lie on at most fifteen lines
through the origin. Since $E_{ab}$ vanishes on
$\ker L_a\cap\ker L_b$, we may write
\begin{equation*}
    E_{ab}=c_{ab}L_a+d_{ab}L_b,\qquad c_{ab},d_{ab}\in\F_p.
\end{equation*}
If $d_{ab}=0$, then $L_a$ is a linear combination of $N_a$ and $N_b$,
contrary to Lemma~\ref{geom:good-independence}. Similarly $c_{ab}\ne0$.
For distinct $a,b,c\in J$, the forms $L_a,L_b,L_c$ are linearly
independent. Comparing the coefficients of $L_b$ and $L_c$ in any
linear relation between $E_{ab}$ and $E_{ac}$, we see that these
two forms are linearly independent.

If $a,b,c$ are pairwise nonadjacent, then
\begin{equation*}
    E_{ab}(t)=E_{ac}(t)=0.
\end{equation*}
These equations restrict $t$ to a line in $\F_p^3$. If $a$ is
isolated, the same equations hold for any two distinct $b,c\in
J\setminus\{a\}$, so we may fix one such pair for each $a$.
As $|J|=5$, this gives at most $\binom53+5=15$ lines in all.
If $t$ is exceptional, so is $\lambda t$ for every
$\lambda\in\F_p^\times$, since the graph is unchanged. We call
$\F_p t$ an \emph{exceptional line} in this case.

\begin{proposition}\label{fin:regular}
    Let $m$ be good and squarefree. For $a\in J$, let
    $g_a:(\Z/m\Z)^2\to[0,\infty)$. Then we have
    \begin{equation}\label{fin:regular-prime}
        \E_{\substack{r\in\Z/m\Z\\t\in(\Z/m\Z)^3}}
        \1_{(r,m)=1}\1_{t\ {\rm regular\ modulo\ every}\ p\mid m}
        \prod_{a\in J}g_a(L_a(t),2rN_a(t))
        \le 22^{\omega(m)}\prod_{a\in J}\|g_a\|_{5/2}.
    \end{equation}
\end{proposition}

\begin{proof}
    We first suppose that $m=p$ is a good prime. For distinct
    $a,b\in J$, the map $(r,t)\mapsto(F_a(r,t),F_b(r,t))$ is injective
    on the set where $r\ne0$ and $E_{ab}(t)\ne0$, as shown above.
    Hence
    \begin{align*}
        &\frac1{p^4}\sum_{r\in\F_p^\times}
           \sum_{\substack{t\in\F_p^3\\ E_{ab}(t)\ne0}}
              \big(g_a(F_a(r,t))g_b(F_b(r,t))\big)^{5/2}\\
        &\qquad\le \frac1{p^4}\sum_{x,y\in\F_p^2}g_a(x)^{5/2}g_b(y)^{5/2}
          =\|g_a\|_{5/2}^{5/2}\|g_b\|_{5/2}^{5/2}.
    \end{align*}

    Let $t$ be regular. We claim that the graph defined above contains
    either a cycle of length five or a triangle and a disjoint edge.
    Suppose first that the graph contains no triangle. For any vertex
    $a$, its neighbours are pairwise nonadjacent, and hence there are
    at most two of them. The nonneighbours of $a$ in $J\setminus\{a\}$
    are pairwise adjacent, since otherwise two of them together with
    $a$ would be pairwise nonadjacent. There are at most two such
    vertices, as the graph contains no triangle. Thus every vertex has
    degree two, and the graph is a cycle of length five.

    Suppose now that the graph contains a triangle and denote the
    two other vertices by $x,y$. If $x,y$ are adjacent, the claim
    follows. Otherwise each of $x,y$ has a neighbour in the triangle,
    and every vertex of the triangle is adjacent to at least one of
    $x,y$. We may suppose that $x$ has at least two neighbours in
    the triangle. If it has exactly two, these two vertices together
    with $x$ form a triangle and the third vertex is adjacent to $y$.
    If it has three, choose any edge from $y$ to the triangle. The
    remaining two vertices of the original triangle together with
    $x$ form the required triangle.

    Fix one of these configurations. In the first case denote the
    five edges of the cycle by $a_jb_j$, $1\le j\le5$. In the second
    case take the three edges of the triangle and count the disjoint
    edge twice. In either case each vertex occurs exactly twice.
    Let $\mathcal T$ be the set of $t$ for which all these edges
    occur. Writing $G_a=g_a(F_a(r,t))$, we have
    \begin{equation*}
        \prod_{a\in J}G_a=\prod_{j=1}^5(G_{a_j}G_{b_j})^{1/2}.
    \end{equation*}
    Applying H\"older's inequality with exponent five and then the
    preceding estimate for each pair, we obtain
    \begin{align*}
        \frac1{p^4}\sum_{r\in\F_p^\times}\sum_{t\in\mathcal T}
                  \prod_{a\in J}G_a
        &\le \prod_{j=1}^5\bigg(\frac1{p^4}
              \sum_{r\in\F_p^\times}\sum_{t\in\mathcal T}
                (G_{a_j}G_{b_j})^{5/2}\bigg)^{1/5}\\
        &\le \prod_{j=1}^5
             \big(\|g_{a_j}\|_{5/2}\|g_{b_j}\|_{5/2}\big)^{1/2}
         =\prod_{a\in J}\|g_a\|_{5/2}.
    \end{align*}
    There are $4!/2=12$ cycles of length five on $J$ and $\binom53=10$
    choices for the triangle. Summing over these choices proves
    \eqref{fin:regular-prime} for $m=p$.

    For general $m$, write $m=pn$ with $p$ prime. Since $m$ is
    squarefree, $(p,n)=1$. By the Chinese remainder theorem we may
    regard $g_a$ as a function of $z\in\F_p^2$ and $z'\in(\Z/n\Z)^2$.
    Fix $r,t$ modulo $n$ and apply the result for $p$ to the average
    over $r,t$ modulo $p$. Averaging now over $r,t$ modulo $n$, we
    obtain at most $22$ times the left hand side of
    \eqref{fin:regular-prime} with $m$ replaced by $n$ and $g_a$ replaced by
    \begin{equation*}
        g'_a(z')=\big(\E_{z\in\F_p^2}g_a(z,z')^{5/2}\big)^{2/5}.
    \end{equation*}
    Since $\|g'_a\|_{5/2}=\|g_a\|_{5/2}$, induction on $\omega(m)$
    proves \eqref{fin:regular-prime}. For $m=1$ the two sides are equal.
\end{proof}

\subsection{Exceptional directions}

We next estimate the contribution to \eqref{fin:Pplus} from those
$t$ which are zero or exceptional modulo some prime factor of $q$.
Write $q=kl$, where $(k,l)=1$. We shall need a mean square estimate
for $\mathcal A_{g,h}(u,v)$ with $u$ fixed and $v$ restricted to a
residue class modulo $l$.

For $x,u\in\Z/q\Z$, write
$(x_k,x_l)$ and $(u_k,u_l)$ for their residues modulo $k$ and $l$.
For $v\in\Z/q\Z$, define $v_k,v_l$ by
\begin{equation*}
    lv_k\equiv v\pmod k,\qquad kv_l\equiv v\pmod l.
\end{equation*}
Then $e_q(vx)=e_k(v_kx_k)e_l(v_lx_l)$.
With this notation we write $\mathcal A_{g,h}(u,v)$ as
$\mathcal A_{g,h}(u_k,u_l;v_k,v_l)$.

\begin{lemma}\label{fin:partial-parseval}
    Let $g,h:\Z/q\Z\to\C$. For fixed $u_k,u_l$ and $v_l$, we have
    \begin{equation}\label{fin:partial-fixed-shift}
        \E_{v_k\in\Z/k\Z}
        |\mathcal A_{g,h}(u_k,u_l;v_k,v_l)|^2
        \le \frac1k\|g\|_\infty^2\|h\|_\infty^2.
    \end{equation}
\end{lemma}

\begin{proof}
    By the Chinese remainder theorem we may write $g(x)=g(x_k,x_l)$
    and similarly for $h$. For fixed $x_k\in\Z/k\Z$, put
    \begin{equation*}
        H(x_k)=\E_{x_l\in\Z/l\Z}\overline{g(x_k,x_l)}
               h(x_k+u_k,x_l+u_l)e_l(v_lx_l).
    \end{equation*}
    By \eqref{fin:cross-ambiguity} we have
    \begin{equation*}
        \mathcal A_{g,h}(u_k,u_l;v_k,v_l)
        =\E_{x_k\in\Z/k\Z}H(x_k)e_k(v_kx_k).
    \end{equation*}
    Squaring the absolute value and using orthogonality in $v_k$,
    we obtain
    \begin{equation*}
        \E_{v_k\in\Z/k\Z}|\mathcal A_{g,h}(u_k,u_l;v_k,v_l)|^2
        =\frac1k\E_{x_k\in\Z/k\Z}|H(x_k)|^2
        \le \frac1k\|g\|_\infty^2\|h\|_\infty^2.
        \qedhere
    \end{equation*}
\end{proof}

\begin{proposition}\label{fin:exceptional}
    Suppose that $q$ is good and squarefree and write $q=d_0d_1m$.
    In \eqref{fin:Pplus} restrict $t$ modulo each $p\mid q$ as follows.
    For $p\mid d_0$ take $t=0$, for $p\mid d_1$ take $t$ on a fixed
    exceptional line with the origin removed, and for $p\mid m$ take
    $t$ regular. Put $A_\infty=\max_{a\in J}\|f_a\|_\infty$.
    Then the contribution of these $t$ to $P_q^+(f)$ is
    \begin{equation}\label{fin:exceptional-bound}
        \ll C^{\omega(q)}q^{-3}d_0^{-1}d_1^{-1/5}
          \|f_i\|_2^2 A_\infty^{10},
    \end{equation}
    where $C$ is an absolute constant. The same estimate holds
    after summing over the choices of the exceptional lines.
\end{proposition}

\begin{proof}
    Put $e=d_0d_1$, so that $q=em$ and $(e,m)=1$. Write $t_e,t_m$
    for the residues of $t$ modulo $e,m$, respectively. Choose
    $r_e,r_m$ so that $e_q(rx)=e_e(r_ex_e)e_m(r_mx_m)$.
    Then $(r,q)=1$ if and only if $(r_e,e)=(r_m,m)=1$.
    The proportion of $t_e\in(\Z/e\Z)^3$ satisfying the above
    restrictions is
    \begin{equation*}
        \prod_{p\mid d_0}\frac1{p^3}
        \prod_{p\mid d_1}\frac{p-1}{p^3}\le d_0^{-3}d_1^{-2}.
    \end{equation*}

    Fix such a $t_e$. For $a\in J$ and fixed $r_e$, put
    \begin{equation*}
        b_a(r_e)=\bigg(\E_{u_m,v_m\in\Z/m\Z}
          |\mathcal A_{f_a}(L_a(t_e),u_m;2r_eN_a(t_e),v_m)|^{5/2}
                       \bigg)^{2/5}.
    \end{equation*}
    In \eqref{fin:Pplus} the arguments $u_m,v_m$ are $L_a(t_m)$ and
    $2r_mN_a(t_m)$, respectively. Applying Proposition~\ref{fin:regular}
    to the average over $r_m,t_m$, we obtain
    \begin{align*}
        &\E_{\substack{r_m\in\Z/m\Z\\t_m\in(\Z/m\Z)^3}}
          \1_{(r_m,m)=1}\1_{t_m\ {\rm regular\ modulo\ every}\ p\mid m}
          \prod_{a\in J}|\mathcal A_{f_a}(L_a(t),2rN_a(t))|\\*
        &\hspace{35mm}\le 22^{\omega(m)}\prod_{a\in J}b_a(r_e).
    \end{align*}
    Since the summands are nonnegative, we may omit the condition
    $(r_e,e)=1$ in the remaining average over $r_e\in\Z/e\Z$.

    We first estimate $b_a(r_e)$ for fixed $r_e$. Since
    $|\mathcal A_{f_a}|\le A_\infty^2$, we have
    $|\mathcal A_{f_a}|^{5/2}\le A_\infty|\mathcal A_{f_a}|^2$.
    For each $u_m$, applying \eqref{fin:partial-fixed-shift} to the
    average over $v_m$ gives
    \begin{equation*}
        b_a(r_e)^{5/2}\le \frac{A_\infty^5}{m}.
    \end{equation*}

    We now average over $r_e$. For each $p\mid d_1$ we have
    $t_e\ne0$ modulo $p$. By Lemma~\ref{geom:good-independence},
    any three of the $N_a$ are linearly independent over $\F_p$.
    Hence we may choose $a=a(p)\in J$ such that
    $N_a(t_e)\ne0\pmod p$. For $a\in J$ put
    \begin{equation*}
        k_a=\prod_{\substack{p\mid d_1\\a(p)=a}}p,\qquad
        \prod_{a\in J}k_a=d_1.
    \end{equation*}
    In particular, $(2N_a(t_e),k_a)=1$.

    Fix $a\in J$ and put $l_a=e/k_a$. We use the decomposition
    $q=(mk_a)l_a$. Fix $u_m$ and the residue of $r_e$ modulo $l_a$.
    Then the shift is fixed modulo $q$, as is the frequency modulo
    $l_a$. To determine the frequency $\nu$ modulo $mk_a$, recall
    that $v\equiv 2mr_eN_a(t_e)\pmod e$ and $v\equiv ev_m\pmod m$.
    Since $l_a\nu\equiv v\pmod{mk_a}$, we have
    \begin{equation*}
        l_a\nu\equiv 2mr_eN_a(t_e)\pmod{k_a},\qquad
        \nu\equiv k_av_m\pmod m.
    \end{equation*}
    Since $(k_a,ml_a)=(2N_a(t_e),k_a)=1$, the map
    $(r_e\bmod k_a,v_m)\mapsto\nu\bmod mk_a$ is a bijection.
    Applying \eqref{fin:partial-fixed-shift} with $k=mk_a$ and
    $l=l_a$, and then averaging over $u_m$ and $r_e\bmod l_a$, we obtain
    \begin{equation*}
        \E_{r_e\in\Z/e\Z} b_a(r_e)^{5/2}
        \le \frac{A_\infty^5}{mk_a}.
    \end{equation*}
    Combining the last two estimates for $b_a$, we have
    \begin{equation*}
        \E_{r_e\in\Z/e\Z} b_a(r_e)^5
        \le \max_{r_e\in\Z/e\Z} b_a(r_e)^{5/2}
             \E_{r_e\in\Z/e\Z} b_a(r_e)^{5/2}
        \le \frac{A_\infty^{10}}{m^2k_a}.
    \end{equation*}
    It follows from H\"older's inequality that
    \begin{equation*}
        \E_{r_e\in\Z/e\Z}\prod_{a\in J} b_a(r_e)
        \le\prod_{a\in J}\bigg(\E_{r_e\in\Z/e\Z} b_a(r_e)^5\bigg)^{1/5}
        \le \frac{A_\infty^{10}}{m^2d_1^{1/5}}.
    \end{equation*}

    The last bound is uniform in $t_e$. Recalling the factor
    $q^{-1}\|f_i\|_2^2$ in \eqref{fin:Pplus} and averaging over
    $t_e$, we see that the required contribution is at most
    \begin{equation*}
        \frac{\|f_i\|_2^2}{q}\cdot d_0^{-3}d_1^{-2}\cdot
        22^{\omega(m)}\frac{A_\infty^{10}}{m^2d_1^{1/5}}
        =\frac{22^{\omega(m)}\|f_i\|_2^2A_\infty^{10}}
               {q^3d_0d_1^{1/5}}.
    \end{equation*}
    There are at most fifteen choices of the exceptional line at
    each $p\mid d_1$. Since $22^{\omega(m)}15^{\omega(d_1)}
    \le 22^{\omega(q)}$, this proves \eqref{fin:exceptional-bound}.
\end{proof}

\noindent\textit{Remark.}
In \eqref{fin:exceptional-bound} one may replace $d_1^{-1/5}$ by
$d_1^{-3/5}$. Indeed, for each $p\mid d_1$ at most two of the
$N_a(t_e)$ vanish modulo $p$. Choose three indices $a$ for which
$N_a(t_e)\ne0\pmod p$ and include $p$ in each of the corresponding
$k_a$. The estimate for the fifth moment of $b_a$ uses only
$(k_a,me/k_a)=1$ and $(2N_a(t_e),k_a)=1$. It therefore holds for
each $a$ with these choices. Applying H\"older's inequality as above
now gives the factor $(\prod_{a\in J}k_a)^{-1/5}=d_1^{-3/5}$.

\section{The prime model on good squarefree moduli}\label{sec:prime-model-expanded}

Let $q$ be good and squarefree and put $f_j=f_{q,\xi_j}$ as in
\eqref{eq:prime-fold-expanded}. We first explain where a saving is
needed. For $t$ regular modulo every prime dividing $q$, we apply
\eqref{fin:regular-prime} to the product in \eqref{fin:Pplus}.
Each of the five norms in \eqref{fin:ambiguity-interpolation}
contributes a factor $q^{-2/5}$. Together with the factors in
\eqref{fin:J-P} and \eqref{fin:Pplus} this gives
\begin{equation*}
    \frac{q^3}{\phi(q)}\cdot\frac1q\cdot(q^{-2/5})^5
        =\frac1{\phi(q)}.
\end{equation*}
Summing $1/\phi(q)$ over $H<q\le2H$ gives no logarithmic saving.
We therefore split the prime weight into the Heath--Brown model and a
remainder. In terms containing the remainder we use its small $U^3$
norm in \eqref{fin:ambiguity-interpolation}. For the term containing
only the model we shall use Fourier inversion to gain a further
factor $q^{-1}$.

\subsection{Approximation of the prime weights}

Let $\Lambda$ denote the von Mangoldt function. For a power of two
$Y$ put
\begin{equation*}
    \Lambda_{<Y}(n)=\sum_{d<Y}\frac{\mu(d)}{\phi(d)}
       \sum_{a\in(\Z/d\Z)^\times}e_d(an).
\end{equation*}
Replacing $\vartheta$ in \eqref{eq:prime-fold-expanded} by
$\Lambda_{<Y}$, we define
\begin{equation*}
    g_{q,\xi}(u)=\frac qX
    \sum_{\substack{1\le n\le X\\ n\equiv u\pmod q}}
        \Lambda_{<Y}(n)e(\xi n/X),\qquad
    h_{q,\xi}(u)=f_{q,\xi}(u)-g_{q,\xi}(u).
\end{equation*}
Here and below $\|\cdot\|_{U^3[X]}$ denotes the Gowers norm of the
zero extension from $[X]$ to $\Z$, normalized so that
$\|\1_{[X]}\|_{U^3[X]}=1$.

\begin{lemma}\label{lem:polylog-comparison-expanded}
    For every $D>0$ there exists a constant $C_D>0$ such that,
    for some dyadic integer $Y\asymp (\log X)^{C_D}$, we have
    \begin{equation}\label{eq:interval-comparison-expanded}
        \|\Lambda-\Lambda_{<Y}\|_{U^3[X]}\ll_D (\log X)^{-D}.
    \end{equation}
    Moreover, uniformly for odd $q\le X$ and $\xi\in\R$, we have
    \begin{align}
        \|h_{q,\xi}\|_{U^3(\Z/q\Z)}
            &\ll_D (\log X)^{-D},\label{eq:remainder-comparison-expanded}\\
        \|g_{q,\xi}\|_2+\|h_{q,\xi}\|_2
            &\ll_D (\log X)^{1/2},\label{eq:model-two-norm-expanded}\\
        \sum_{k\in\Z/q\Z}|\widehat g_{q,\xi}(k)|
            &\ll Y\log X.\label{eq:model-fourier-mass-expanded}
    \end{align}
\end{lemma}

\begin{proof}
    Let $Y_0$ be the largest power of two not exceeding
    $\exp((\log X)^{1/10})$. We use Propositions~2.1 and~3.1 of
    Fornal, Fragkos, Krause, Lacey, Mousavi and Sun~\cite{ff},
    with the interval normalization in \cite[(1.23)]{ff}.
    By \cite[Proposition~3.1]{ff}, we have
    \begin{equation*}
        \|\Lambda-\Lambda_{<Y_0}\|_{U^3[X]}\ll_D (\log X)^{-D}.
    \end{equation*}
    Indeed, the sum in \cite[(1.5)]{ff} runs over dyadic blocks.
    The endpoint $d=Y_0$ contributes zero since $\mu(Y_0)=0$
    for sufficiently large $X$. Take $C_D>4D$ and choose $Y$ dyadic
    with $(\log X)^{C_D}\le Y<2(\log X)^{C_D}$. Since $Y_0^{20}\le X$,
    it follows from \cite[Proposition~2.1]{ff}, with $\eps=1/8$, that
    \begin{equation*}
        \|\Lambda_{<Y_0}-\Lambda_{<Y}\|_{U^3[X]}
        \le \sum_{\substack{Y<Z\le Y_0\\ Z\ {\rm dyadic}}}
            \|\Lambda_{<Z}-\Lambda_{<Z/2}\|_{U^3[X]}
        \ll Y^{-1/4}.
    \end{equation*}
    This proves \eqref{eq:interval-comparison-expanded}. The same
    estimate holds with either convention for the initial interval.
    To pass from $\{0,\ldots,X-1\}$ to $[X]$ after the dyadic
    summation, the two endpoints cost $O((Y+\log X)X^{-1/2})$.
    Indeed, $|\Lambda_{<Y}|\le Y$ and a point mass has normalized
    $U^3$ norm $O(X^{-1/2})$, since
    $\|\1_{[X]}\|_{U^3(\Z)}^8\asymp X^4$ with counting measure.

    We now deduce \eqref{eq:remainder-comparison-expanded} from
    \eqref{eq:interval-comparison-expanded}. Choose an odd multiple
    $T$ of $q$ with $8X\le T\le10X$. For a function $w$ on $[X]$
    define $W$ on $\Z/T\Z$ by $W(n)=w(n)e(\xi n/X)$ for $n\in[X]$
    and $W(n)=0$ otherwise. If the eight vertices in
    \eqref{eq:gowers-definition} lie in $[X]$, the alternating sum
    on each face is divisible by $T$ and has absolute value less
    than $2X$. Hence it is zero in $\Z$. Thus the vertices form a
    cube in $\Z$ and the factors $e(\xi n/X)$ cancel. Consequently,
    \begin{equation*}
        \|W\|_{U^3(\Z/T\Z)}
        =\|\1_{[X]}\|_{U^3(\Z/T\Z)}\|w\|_{U^3[X]}
        \le \|w\|_{U^3[X]}.
    \end{equation*}

    For $u\in\Z/q\Z$, averaging $W$ over the residue class $u$ gives
    \begin{equation*}
        \frac qT\sum_{j=0}^{T/q-1}W(u+jq)
        =\frac XT\cdot\frac qX
        \sum_{\substack{1\le n\le X\\ n\equiv u\pmod q}}
             w(n)e(\xi n/X).
    \end{equation*}
    The left hand side, regarded as a function on $\Z/T\Z$, has
    the same $U^3$ norm as on $\Z/q\Z$, by \eqref{eq:gowers-definition}.
    Since averaging translates does not increase the $U^3$ norm, taking
    $w=\vartheta-\Lambda_{<Y}$ we obtain
    \begin{equation*}
        \frac XT\|h_{q,\xi}\|_{U^3(\Z/q\Z)}
        \le \|\Lambda-\Lambda_{<Y}\|_{U^3[X]}
             +\|\Lambda-\vartheta\|_{U^3[X]}.
    \end{equation*}

    To estimate the last term, apply Cauchy's inequality in
    \eqref{eq:gowers-definition}, separating the four vertices with
    $|\epsilon|$ even from those with $|\epsilon|$ odd. In either
    case the matrix of the four linear forms in $x,h_1,h_2,h_3$ has
    determinant $\pm2$. Hence, on any cyclic group of odd order,
    $\|F\|_{U^3}\le\|F\|_2$. Applying this to the zero extension
    of $\Lambda-\vartheta$ on $\Z/T\Z$, and observing that
    $\|\1_{[X]}\|_{U^3(\Z/T\Z)}\ge X/T$ by averaging translates, we have
    \begin{equation*}
        \|\Lambda-\vartheta\|_{U^3[X]}
        \ll \bigg(\frac1X\sum_{\substack{p^j\le X\\j\ge2}}(\log p)^2\bigg)^{1/2}
        \ll X^{-1/4}(\log X)^2.
    \end{equation*}
    This together with \eqref{eq:interval-comparison-expanded} gives
    \eqref{eq:remainder-comparison-expanded}.

    Put
    \begin{equation*}
        K_X(\alpha)=\frac1X\sum_{1\le n\le X}e(\alpha n).
    \end{equation*}
    Then $|K_X(\alpha)|\ll\min\{1,(X\|\alpha\|_{\T})^{-1}\}$.
    Any two distinct reduced fractions $a/d$ occurring in
    $\Lambda_{<Y}$ are at distance at least $Y^{-2}$ in $\T$.
    Expanding the square and separating the terms with equal
    fractions, we obtain
    \begin{equation*}
        \frac1X\sum_{1\le n\le X}|\Lambda_{<Y}(n)|^2
        \le \sum_{d<Y}\frac{\mu(d)^2}{\phi(d)}
        +O\bigg(\frac{Y^2}{X}\bigg(\sum_{d<Y}|\mu(d)|\bigg)^2\bigg)
        \ll_D \log X.
    \end{equation*}
    Indeed, the first sum is at most
    $\prod_{p<Y}(1+1/(p-1))\ll\log Y$.
    Since each residue class contains at most $2X/q$ integers in
    $[X]$, Cauchy's inequality gives
    \begin{equation*}
        \|g_{q,\xi}\|_2^2\le\frac2X
        \sum_{1\le n\le X}|\Lambda_{<Y}(n)|^2\ll_D\log X.
    \end{equation*}
    Now \eqref{eq:model-two-norm-expanded} follows from
    \eqref{eq:raw-fold-norms-expanded} and $h_{q,\xi}=f_{q,\xi}-g_{q,\xi}$.

    Finally, by the definition of $g_{q,\xi}$, we have
    \begin{equation*}
        \widehat g_{q,\xi}(k)=\sum_{d<Y}\frac{\mu(d)}{\phi(d)}
        \sum_{a\in(\Z/d\Z)^\times}
        K_X\bigg(\frac ad+\frac{\xi}{X}-\frac kq\bigg).
    \end{equation*}
    For fixed $\alpha\in\T$ there are at most two points $k/q$
    at distance in $[j/q,(j+1)/q)$ from $\alpha$. Hence
    \begin{equation*}
        \sum_{k\in\Z/q\Z}|K_X(\alpha-k/q)|
        \ll 1+\frac qX\sum_{j=1}^q\frac1j\ll\log X.
    \end{equation*}
    Taking $\alpha=a/d+\xi/X$ and summing over $a$ and $d$ gives
    \eqref{eq:model-fourier-mass-expanded}.
\end{proof}

\subsection{Restriction to a residue class}

Suppose that $q=em$ and $(e,m)=1$. By the Chinese remainder
theorem, we write $x\in\Z/q\Z$ as $(u,v)\in(\Z/e\Z)\times(\Z/m\Z)$.
For $w:\Z/q\Z\to\C$ and fixed $u\in\Z/e\Z$, put $w^u(v)=w(u,v)$.

\begin{lemma}\label{lem:physical-slices}
    For every $u\in\Z/e\Z$ we have
    \begin{equation}\label{eq:slice-norms-expanded}
        \|w^u\|_2\le e^{1/2}\|w\|_2,\qquad
        \|w^u\|_{U^3(\Z/m\Z)}\le e^{1/2}\|w\|_{U^3(\Z/q\Z)}.
    \end{equation}
\end{lemma}

\begin{proof}
    The first inequality follows from
    $\|w\|_2^2=e^{-1}\sum_{u\in\Z/e\Z}\|w^u\|_2^2$.
    For the second, put $w_u(x)=w(x)\1_{x\equiv u\pmod e}$. Since
    \begin{equation*}
        w_u(x)=\frac1e\sum_{h\in\Z/e\Z}e_e(-hu)w(x)e_e(hx),
    \end{equation*}
    the triangle inequality and invariance under multiplication by
    a character give
    $\|w_u\|_{U^3(\Z/q\Z)}\le\|w\|_{U^3(\Z/q\Z)}$.
    All the vertices in \eqref{eq:gowers-definition} are congruent
    to $u$ modulo $e$ if and only if
    \begin{equation*}
        x\equiv u\pmod e,\qquad h_1\equiv h_2\equiv h_3\equiv0\pmod e.
    \end{equation*}
    Thus $\|w_u\|_{U^3(\Z/q\Z)}^8=e^{-4}\|w^u\|_{U^3(\Z/m\Z)}^8$.
    This proves \eqref{eq:slice-norms-expanded}.
\end{proof}

Write $b=(b_e,b_m)$ in residue coordinates. In the frequency
variable choose $v_e,v_m$ by $mv_e\equiv v\pmod e$ and
$ev_m\equiv v\pmod m$, so that
$e_q(vx)=e_e(v_ex_e)e_m(v_mx_m)$. Averaging first over $x_m$
in \eqref{fin:cross-ambiguity}, we obtain
\begin{equation}\label{eq:cross-slice-formula-expanded}
    \mathcal A_{w,w'}(b_e,b_m;v_e,v_m)
    =\E_{u\in\Z/e\Z}e_e(v_eu)
       \mathcal A_{w^u,(w')^{u+b_e}}(b_m,v_m).
\end{equation}

\subsection{The joint mean at squarefree moduli}

\begin{proposition}\label{prop:squarefree-prime-expanded}
    There is an absolute constant $C$ such that for every $E>0$
    there exists $B(E)>0$ with the following property.
    Suppose that $q$ is good and squarefree and
    $(\log X)^{B(E)}\le q\le X$. Then we have
    \begin{equation}\label{eq:squarefree-prime-expanded}
        \sup_{\boldsymbol\xi\in\R^6}
        \mathcal J_q(f_{q,\xi_1},\ldots,f_{q,\xi_6})
        \ll_{E,\mathcal Q}\frac{C^{\omega(q)}}{\phi(q)}(\log X)^{-E}.
    \end{equation}
\end{proposition}

\begin{proof}
    Fix $\boldsymbol\xi\in\R^6$ and put $f_j=f_{q,\xi_j}$ for $j\in[6]$.
    We estimate $P_q^+(f)$ in \eqref{fin:Pplus}. For each $t\in(\Z/q\Z)^3$,
    write $q=d_0d_1m$ as in Proposition~\ref{fin:exceptional}. Thus
    $d_0$ is the product of the primes $p\mid q$ for which $t=0$
    modulo $p$, and $m$ is the product of those for which $t$ is
    regular modulo $p$. At each prime dividing $d_1$, $t$ is nonzero
    and exceptional. Put $e=d_0d_1$.

    Suppose first that $e>(\log X)^T$, where $T$ will be chosen later.
    Since $d_0^{-1}d_1^{-1/5}\le e^{-1/5}$, by
    Proposition~\ref{fin:exceptional} and \eqref{eq:raw-fold-norms-expanded}
    the contribution of these $t$ to \eqref{fin:Pplus} is
    \begin{equation}\label{eq:large-exceptional-cost-expanded}
        \ll C^{\omega(q)}q^{-3}(\log X)^{11-T/5}.
    \end{equation}
    Here we have used the fact that there are at most $3^{\omega(q)}$
    choices for $(d_0,d_1,m)$. In view of the last line of the
    proof of Proposition~\ref{fin:exceptional}, we can take $C=3\cdot22$
    throughout this proof.

    We now suppose that $e\le(\log X)^T$. For $a\in J$, put
    $g_a=g_{q,\xi_a}$ and $h_a=h_{q,\xi_a}$. By \eqref{fin:cross-ambiguity},
    \begin{equation*}
        \mathcal A_{f_a}=\mathcal A_{g_a}
          +\mathcal A_{g_a,h_a}+\mathcal A_{h_a,g_a}+\mathcal A_{h_a}.
    \end{equation*}
    Taking absolute values and multiplying over $a\in J$, we first
    consider those terms in which at least one $h_a$ occurs.

    Fix $r$ and $t$ modulo $e$. Then the shift $b_e$ and the frequency
    $v_e$ modulo $e$ in each of the five correlations are fixed.
    For $w,w'\in\{g_a,h_a\}$, put
    \begin{equation*}
        A(w,w')=\bigg(\E_{b_m,v_m\in\Z/m\Z}
        |\mathcal A_{w,w'}(b_e,b_m;v_e,v_m)|^{5/2}\bigg)^{2/5}.
    \end{equation*}
    Applying \eqref{eq:cross-slice-formula-expanded}, Lemma~\ref{fin:ambiguity-norms}
    and Lemma~\ref{lem:physical-slices} successively, we have
    \begin{align*}
        A(w,w')&\le \E_{u\in\Z/e\Z}
             \|\mathcal A_{w^u,(w')^{u+b_e}}\|_{5/2}\\
        &\le em^{-2/5}(\|w\|_2\|w'\|_2)^{3/5}
                       (\|w\|_{U^3}\|w'\|_{U^3})^{2/5}.
    \end{align*}
    Since $q$ is odd, $\|w\|_{U^3}\le\|w\|_2$. It follows from
    \eqref{eq:model-two-norm-expanded} that
    $A(w,w')\ll_D em^{-2/5}\log X$. If $w=h_a$ or $w'=h_a$,
    by \eqref{eq:remainder-comparison-expanded} we have
    \begin{equation*}
        A(w,w')\ll_D em^{-2/5}(\log X)^{1-2D/5}.
    \end{equation*}

    The direction $t$ is regular modulo each prime dividing $m$.
    Hence we may apply Proposition~\ref{fin:regular} to the average
    over $r,t$ modulo $m$. The change from residue coordinates to
    frequency coordinates amounts to multiplying $r$ by a fixed unit
    modulo $m$. Averaging now over $r,t$ modulo $e$ and recalling
    that $\|f_i\|_2^2\ll\log X$, we find that the contribution of
    the terms containing some $h_a$, for fixed $d_0,d_1,m$, is
    \begin{align}
        &\ll_D C^{\omega(q)}\frac{\log X}{q}
           (em^{-2/5}\log X)^5(\log X)^{-2D/5}\notag\\
        &\ll_D C^{\omega(q)}q^{-3}(\log X)^{7T+6-2D/5},
           \label{eq:mixed-cost-expanded}
    \end{align}
    since $q^{-1}e^5m^{-2}=q^{-3}e^7$. Before summing over
    factorizations the factor from Proposition~\ref{fin:regular}
    is $22^{\omega(m)}$. Summing over at most $3^{\omega(q)}$
    choices and absorbing the $4^5$ terms of the expansion in the
    implied constant gives \eqref{eq:mixed-cost-expanded} with the
    same $C$.

    It remains to estimate the term $\prod_{a\in J}|\mathcal A_{g_a}|$.
    By Fourier inversion in \eqref{fin:cross-ambiguity}, we have
    \begin{equation*}
        \mathcal A_{g_a}(u,v)
        =\sum_{k\in\Z/q\Z}\overline{\widehat g_a(k+v)}
          \widehat g_a(k)e_q(ku).
    \end{equation*}
    Put $b_a(v)=\sum_{k\in\Z/q\Z}|\widehat g_a(k+v)\widehat g_a(k)|$.
    Then $|\mathcal A_{g_a}(u,v)|\le b_a(v)$ and, by
    \eqref{eq:model-fourier-mass-expanded},
    \begin{equation*}
        \sum_{v\in\Z/q\Z} b_a(v)
         =\bigg(\sum_{k\in\Z/q\Z}|\widehat g_a(k)|\bigg)^2
         \ll Y^2(\log X)^2.
    \end{equation*}
    Fix $r\in(\Z/q\Z)^\times$. Since $2r$ is a unit modulo $q$ and
    the coefficient matrix of any three of the $N_a$ in \eqref{geom:q3}
    is invertible modulo $q$ by Lemma~\ref{geom:good-independence},
    the map $t\mapsto(2rN_a(t))_{a\in J}$ is injective. Dropping
    the condition $e\le (\log X)^T$ and summing over all $t$ at once, we obtain
    \begin{equation*}
        \E_{t\in(\Z/q\Z)^3}\prod_{a\in J} b_a(2rN_a(t))
        \le \frac1{q^3}\prod_{a\in J}\sum_{v\in\Z/q\Z} b_a(v)
        \ll q^{-3}Y^{10}(\log X)^{10}.
    \end{equation*}
    Averaging over $r$ as in \eqref{fin:Pplus} and multiplying by
    $q^{-1}\|f_i\|_2^2$, we see that the contribution of this term is
    \begin{equation}\label{eq:model-cost-expanded}
        \ll q^{-4}Y^{10}(\log X)^{11}.
    \end{equation}

    We first take $T>5(E+11)$, and then choose $D$ with
    $2D/5>E+7T+6$. With $C_D$ as in Lemma~\ref{lem:polylog-comparison-expanded},
    take $B(E)>E+10C_D+11$. Combining \eqref{eq:large-exceptional-cost-expanded},
    \eqref{eq:mixed-cost-expanded} and \eqref{eq:model-cost-expanded}, we have
    \begin{equation*}
        P_q^+(f)\ll_{E,\mathcal Q} C^{\omega(q)}q^{-3}(\log X)^{-E}.
    \end{equation*}
    The proposition now follows from \eqref{fin:J-P}.
\end{proof}

\section{Passage to arbitrary moduli}\label{sec:all-moduli-expanded}

In this section the factorization of $q$ will depend only on $q$.
For every positive integer $q$ put
\begin{equation}\label{eq:bad-part}
    t=\prod_{\substack{p\Vert q\\ p\notin\cP_M}}p,\qquad
    e=\rho(q)=q/t .
\end{equation}
Thus $t$ is good and squarefree and $(e,t)=1$. We shall use
Lemma~\ref{out:finite} when $\rho(q)$ is large. For small $\rho(q)$
we fix the residue classes of the first six variables modulo $e$
and apply Proposition~\ref{prop:squarefree-prime-expanded} modulo $t$.

\begin{proposition}\label{prop:joint-shell-expanded}
    For every $E>0$ there exists $C^{\prime}_E>0$ such that, for
    $(\log X)^{C^{\prime}_E}\le H\le X$, we have
    \begin{equation}\label{eq:joint-shell-expanded}
        \sup_{\boldsymbol\xi\in\R^6}
        \sum_{q\in\mathcal I_H}
        \mathcal J_q(f_{q,\xi_1},\ldots,f_{q,\xi_6})
        \ll_{E,\mathcal Q}(\log X)^{-E}.
    \end{equation}
\end{proposition}

\begin{proof}
    Fix $\boldsymbol\xi\in\R^6$ and write
    $f=(f_{q,\xi_1},\ldots,f_{q,\xi_6})$. By
    \eqref{out:joint-allq} and \eqref{eq:raw-fold-norms-expanded},
    \begin{equation}\label{eq:joint-NS-input-expanded}
        \mathcal J_q(f)\ll_{\mathcal Q}
           \frac{\tau(q)}{\phi(q)}(\log X)^{12}.
    \end{equation}
    We first consider those $q\in\mathcal I_H$ for which
    $\rho(q)>(\log X)^\kappa$. For a good prime $p$, we have $\rho(p)=1$
    and $\rho(p^j)=p^j$ for $j\ge2$. Thus
    \begin{equation*}
        \sum_{j\ge0}\frac{\tau(p^j)\rho(p^j)^{1/2}}{\phi(p^j)}
        =1+\frac2{p-1}+\frac3{p-1}+O(p^{-3/2}).
    \end{equation*}
    For each of the finitely many bad primes the series also
    converges. Hence by multiplicativity and Mertens' estimate,
    \begin{equation*}
        \sum_{q\le X}\frac{\tau(q)\rho(q)^{1/2}}{\phi(q)}
        \ll_{\mathcal Q}\prod_{p\le X}
        \bigg(1+\frac5{p-1}+O(p^{-3/2})\bigg)
        \ll_{\mathcal Q}(\log X)^5.
    \end{equation*}
    It follows from \eqref{eq:joint-NS-input-expanded} that
    \begin{equation*}
        \sum_{\substack{q\in\mathcal I_H\\ \rho(q)>(\log X)^\kappa}}
          \mathcal J_q(f)
        \ll_{\mathcal Q}(\log X)^{12-\kappa/2}
        \sum_{q\le X}\frac{\tau(q)\rho(q)^{1/2}}{\phi(q)}
        \ll_{\mathcal Q}(\log X)^{17-\kappa/2}.
    \end{equation*}
    Take $\kappa>2(E+17)$.

    Suppose now that $q=et$ as in \eqref{eq:bad-part}, with
    $e\le(\log X)^\kappa$. For
    $u\in\Z/e\Z$ and $v\in\Z/t\Z$, write $f_{q,\xi}^u(v)$ for the
    value of $f_{q,\xi}$ at the residue class corresponding to $(u,v)$.
    By \eqref{eq:prime-fold-expanded} and orthogonality, we have
    \begin{align}
        f_{q,\xi}^u(v)
        &=\frac tX\sum_{\substack{1\le n\le X\\n\equiv v\pmod t}}
             \vartheta(n)e(\xi n/X)
             \sum_{h\in\Z/e\Z}e_e(h(n-u))\notag\\
        &=\sum_{h\in\Z/e\Z}e_e(-hu)f_{t,\xi+hX/e}(v).
        \label{eq:physical-fold-slice-expanded}
    \end{align}
    Indeed, the inner sum in the first line is $e$ if
    $n\equiv u\pmod e$ and zero otherwise.

    For $\boldsymbol u\in(\Z/e\Z)^6$ put
    $f^{\boldsymbol u}=(f_{q,\xi_j}^{u_j})_{j=1}^6$. Write $s_e,s_t$
    for the residues of $s$ modulo $e,t$, respectively, and choose
    $r_e,r_t$ so that $e_q(rz)=e_e(r_ez)e_t(r_tz)$ for all $z\in\Z$.
    As $r$ runs over $(\Z/q\Z)^\times$, the pair $(r_e,r_t)$ runs
    over $(\Z/e\Z)^\times\times(\Z/t\Z)^\times$ exactly once.
    Grouping the first six variables in \eqref{out:vq} according to
    their residue classes modulo $e$, we obtain
    \begin{equation*}
        V_q(f;r,s)=e^{3/2}\E_{\boldsymbol u\in(\Z/e\Z)^6}
             e_e(r_e\mathcal Q(\boldsymbol u,s_e))
             V_t(f^{\boldsymbol u};r_t,s_t).
    \end{equation*}
    Applying Cauchy's inequality in $\boldsymbol u$ and then averaging
    over $r,s$ gives
    \begin{equation*}
        \mathcal J_q(f)\le e^3\E_{\boldsymbol u\in(\Z/e\Z)^6}
                                     \mathcal J_t(f^{\boldsymbol u}).
    \end{equation*}

    For fixed $r_t,s_t$, we substitute \eqref{eq:physical-fold-slice-expanded}
    in each of the six variables. By multilinearity,
    \begin{equation*}
        V_t(f^{\boldsymbol u};r_t,s_t)
        =\sum_{\boldsymbol h\in(\Z/e\Z)^6}e_e(-\boldsymbol h\cdot\boldsymbol u)
           V_t\big((f_{t,\xi_j+h_jX/e})_{j=1}^6;r_t,s_t\big).
    \end{equation*}
    Squaring the absolute value and averaging over $\boldsymbol u$
    leaves only the terms with $\boldsymbol h=\boldsymbol h'$.
    Averaging over $r_t,s_t$, we therefore have
    \begin{align}
        \mathcal J_q(f)
        &\le e^3\sum_{\boldsymbol h\in(\Z/e\Z)^6}
               \mathcal J_t\big((f_{t,\xi_j+h_jX/e})_{j=1}^6\big)\notag\\
        &\le e^9\sup_{\boldsymbol\eta\in\R^6}
               \mathcal J_t(f_{t,\eta_1},\ldots,f_{t,\eta_6}).
        \label{eq:joint-lift-expanded}
    \end{align}
    Observe that, for each $\boldsymbol h$, the six numbers
    $\xi_j+h_jX/e$ are independent of $r_t$ and $s_t$.

    Let $C$ be the absolute constant in
    Proposition~\ref{prop:squarefree-prime-expanded}. By Mertens' estimate,
    \begin{equation*}
        \sum_{\substack{t\le X\\ t\ {\rm squarefree}}}
            \frac{C^{\omega(t)}}{\phi(t)}
        \le\prod_{p\le X}\bigg(1+\frac C{p-1}\bigg)
        \ll_C(\log X)^C.
    \end{equation*}
    Take $E_1>E+10\kappa+C$ and $C^{\prime}_E>B(E_1)+\kappa$.
    Since $q>H\ge(\log X)^{C^{\prime}_E}$, we have
    $t=q/e>(\log X)^{B(E_1)}$. Applying
    \eqref{eq:squarefree-prime-expanded} to \eqref{eq:joint-lift-expanded}
    and summing first over $t$ gives
    \begin{equation}\label{eq:shell-joint-small-s-expanded}
        \sum_{\substack{q\in\mathcal I_H\\\rho(q)\le(\log X)^\kappa}}
          \mathcal J_q(f)
        \ll_{E_1,\mathcal Q}(\log X)^{C-E_1}
          \sum_{e\le(\log X)^\kappa}e^9
        \ll_{E,\mathcal Q}(\log X)^{-E}.
    \end{equation}
    Combining the two estimates proves \eqref{eq:joint-shell-expanded}.
\end{proof}

\begin{proof}[Proof of Proposition~\ref{prop:narrow-shell}]
    Fix $\boldsymbol\xi\in\R^7$. Since
    $\sum_{q\in\mathcal I_H}\phi(q)\ll H^2$, by Cauchy's
    inequality and \eqref{eq:seventh-cauchy} we have
    \begin{align*}
        \bigg(\sum_{q\in\mathcal I_H}\sum_{r\in(\Z/q\Z)^\times}
              |T_{q,\boldsymbol\xi}(r)|\bigg)^2
        &\ll H^2\sum_{q\in\mathcal I_H}
             \sum_{r\in(\Z/q\Z)^\times}|T_{q,\boldsymbol\xi}(r)|^2\\
        &\le H^2\sum_{q\in\mathcal I_H}\frac{\phi(q)}{q^3}
             \|f_{q,\xi_7}\|_2^2
             \mathcal J_q(f_{q,\xi_1},\ldots,f_{q,\xi_6}).
    \end{align*}
    For $q\in\mathcal I_H$ we have $H^2\phi(q)/q^3\le1$.
    Hence by \eqref{eq:raw-fold-norms-expanded},
    \begin{equation}\label{eq:scalar-shell-expanded}
        \sum_{q\in\mathcal I_H}\sum_{r\in(\Z/q\Z)^\times}
              |T_{q,\boldsymbol\xi}(r)|
        \ll (\log X)^{1/2}
          \bigg(\sum_{q\in\mathcal I_H}
            \mathcal J_q(f_{q,\xi_1},\ldots,f_{q,\xi_6})\bigg)^{1/2}.
    \end{equation}
    Take $C_E=C^{\prime}_{2E+1}$ and apply
    Proposition~\ref{prop:joint-shell-expanded} with $2E+1$ in place
    of $E$. Taking the supremum over $\boldsymbol\xi$ now gives
    \eqref{eq:narrow-shell-target}.
\end{proof}

\section{Completion of the proof}\label{sec:completion}

\begin{proof}[Proof of Theorem~\ref{thm:main}]
    Let $A_0,C_0>0$ be given. Choose $d>3A_0+12$ and
    $E>A_0+5d+2$. With $C_E$ as in Proposition~\ref{prop:narrow-shell},
    take $b>\max\{4A_0+4,C_E\}$. These choices depend only on $A_0$
    and the fixed form $\mathcal Q$. In particular,
    $Q=(\log X)^b$ is large enough for
    \eqref{eq:narrow-shell-target} to apply to every interval
    $\mathcal I_H$ used in Section~\ref{sec:narrow-reduction}.
    By \eqref{eq:narrow-arc-reduction} the contribution of
    $\mathfrak m_2$ is
    \begin{equation*}
        \ll_{A_0,\mathcal Q} X^5(\log X)^{1+5d-E}
        \ll X^5(\log X)^{-A_0}.
    \end{equation*}

    It follows from Lemma~\ref{circ:cover} and
    Propositions~\ref{circ:m1} and~\ref{circ:m2} that
    \begin{equation*}
        \bigg|\int_{\T\setminus\mathfrak M}S(\alpha)e(-N\alpha)\,d\alpha\bigg|
        \le \int_{\mathfrak m_1}|S(\alpha)|\,d\alpha
           +\int_{\mathfrak m_2}|S(\alpha)|\,d\alpha
        \ll_{A_0,\mathcal Q} X^5(\log X)^{-A_0}.
    \end{equation*}
    By \eqref{eq:maj-Euler} and \eqref{eq:maj-J-density}, the main
    term in \eqref{eq:maj-evaluation} equals
    $X^5\mathfrak S_{\mathcal Q}(N)\sigma_\infty(N/X^2)$. Combining
    Proposition~\ref{circ:M} with the minor arc estimates gives,
    uniformly for $|N|\le C_0X^2$,
    \begin{equation*}
        R_{\mathcal Q}(N;X)
        =\mathfrak S_{\mathcal Q}(N)\sigma_\infty(N/X^2)X^5
          +O_{A_0,C_0,\mathcal Q}\big(X^5\log^{-A_0}(2X)\big).
        \qedhere
    \end{equation*}
\end{proof}

\section*{Use of artificial intelligence}
The author formulated the problem and directed the research.
GPT~6.1~sol was used to assist in the development of the
proof strategies and the preparation of the manuscript.
The author examined and refined the arguments and takes full
responsibility for the mathematical content of this paper.

\end{document}